\documentclass[11pt]{amsart}

\usepackage{geometry}
\usepackage{amsmath,amssymb}
\usepackage{enumerate}
\usepackage[T1]{fontenc}
\usepackage{lmodern}
\usepackage[utf8]{inputenc}
\usepackage{array}

\newcommand{\needspace}[1]{\par\penalty-100\begingroup\dimen0=\pagegoal\advance\dimen0 by -\pagetotal
  \ifdim\dimen0<#1 \newpage\fi\endgroup}

\IfFileExists{xcolor.sty}{%
  \usepackage{xcolor}
  \colorlet{paperlink}{blue!45!black}
}{%
  \usepackage{color}
  \definecolor{paperlink}{rgb}{0,0,0.45}
}
\IfFileExists{booktabs.sty}{%
  \usepackage{booktabs}
}{%
  \newcommand{\toprule}{\noalign{\hrule height.08em\vskip.65ex}}
  \newcommand{\midrule}{\noalign{\vskip.4ex\hrule height.05em\vskip.65ex}}
  \newcommand{\bottomrule}{\noalign{\vskip.4ex\hrule height.08em}}
}
\usepackage[colorlinks,linkcolor=paperlink,citecolor=paperlink,urlcolor=paperlink]{hyperref}
\hypersetup{
  pdftitle={Reverse Mex in Three-move Subtraction Games},
  pdfauthor={Hikaru Manabe},
  pdfsubject={Combinatorial game theory},
  pdfkeywords={subtraction game, reverse mex, operator orbit, periodicity}}

\theoremstyle{plain}
\newtheorem{theorem}{Theorem}
\newtheorem{corollary}[theorem]{Corollary}
\newtheorem{proposition}[theorem]{Proposition}
\newtheorem{lemma}[theorem]{Lemma}
\theoremstyle{definition}
\newtheorem{definition}[theorem]{Definition}
\newtheorem{example}[theorem]{Example}
\usepackage{etoolbox}
\newcommand{\eodsym}{\ensuremath{\diamond}}
\newcommand{\eodmark}{\leavevmode\unskip\nobreak\hfil\penalty50\hskip1em\hbox{}%
  \nobreak\hfil\eodsym\parfillskip=0pt\finalhyphendemerits=0\par}
\AtEndEnvironment{definition}{\eodmark}
\AtEndEnvironment{example}{\eodmark}

\DeclareMathOperator{\mex}{mex}
\DeclareMathOperator{\Orb}{Orb}
\newcommand{\N}{\ensuremath{\mathbb{N}}}
\newcommand{\Z}{\mathbb{Z}}
\newcommand{\ind}{\mathbf1}
\renewcommand{\ge}{\geqslant}
\renewcommand{\le}{\leqslant}

\title[Reverse Mex in Three-move Subtraction Games]{Reverse Mex in Three-move Subtraction Games}
\author{Hikaru Manabe}
\date{December 31, 2026}
\begin{document}
\raggedbottom
\begin{abstract}
In a subtraction game with moves $0<a<b<c$, reverse mex at $x$
is the least nonnegative integer missing from the Grundy values
at $x+a$, $x+b$ and $x+c$.
For $\gcd(a,b,c)=1$ and $a\ge2$, we give an arithmetic test for
when reverse mex fixes the natural sequence on the entire half-line.
On the period circle of any natural tail, we describe all states
reachable by ordinary and reverse mex and give both actions.
In the graph of moves between positions of value 2 or 3, only
path components with an even number of vertices can change. Their distinct
lengths determine a product of finite chains. In the admissible
$b+c$ branch, we compute these lengths and recover the full
half-line orbit. Even when the circular orbit has one state,
the boundary can produce arbitrarily large finite orbits or an
infinite orbit. For natural and seeded sequences, the indicator
of positions changed by one reverse update has exactly the
original pre-period length.
\end{abstract}
\maketitle

\section{Introduction}\label{sec:intro}
The mex rule reads the values at smaller positions. What happens
if we look the same distances ahead? We ask when this reversal
leaves the sequence unchanged and, when it does change, which
states the two rules can reach together.

In a \emph{subtraction game} with moves $S=\{a,b,c\}$, $0<a<b<c$,
a player at $x\in\N=\{0,1,\ldots\}$ may move to $x-s$ for any
$s\in S$ with $s\le x$. A player unable to move loses.
The \emph{natural Grundy sequence} $G$, or \emph{nim-sequence}, is
defined by
\[
G(x)=\mex\{G(x-s):s\in S,\ s\le x\}.
\]
Here $\mex$ is the least missing nonnegative integer. Thus no option
has nim-value $G(x)$ and every smaller nonnegative value occurs.
The possible values, or colors, are $0,1,2,3$. The zeros are the
losing positions, also called $P$-positions.

On any labeling of the half-line, ordinary mex $F$ reads the legal
positions $x-s$, and reverse mex $B$ reads all three positions $x+s$.
Each operation updates all positions simultaneously. The
\emph{mixed orbit} $\Orb(G)$ consists of all states reachable
from $G$ by finitely many applications of $F$ and $B$, in any
order. Since $FG=G$, this orbit has one state exactly when $BG=G$.

The sequence $G$ eventually repeats a block. Its \emph{pre-period}
is the shortest prefix whose removal leaves a periodic sequence.
An empty pre-period means that $G$ is \emph{purely periodic}.
We extend the repeating part in both directions, keeping each color
at its original index. This gives the \emph{periodic background}.
On a period circle we read indices modulo the period. On the
half-line, $F$ omits any input to the left of the origin.

We call 0 and 1 \emph{low} colors and 2 and 3 \emph{high} colors.
We count the length of a path or a run by its vertices.
The next example shows why pure periodicity alone does not imply
$BG=G$.

\needspace{10\baselineskip}
\begin{samepage}
\begin{example}[A three-state orbit]\label{ex:three}
For $S=\{3,4,8\}$, the natural sequence repeats the first word below.
We show one block of length 12 for each state of the orbit.
\[
000111202313\ \xrightarrow{B}\ 000111202212\
\xrightarrow{B}\ 000111303212.
\]
Read the high positions in steps of $a=3$. The two paths
$(6,9)$ and $(8,11)$ each carry $23$. At position 9 the inputs
to $B$ are $(0,0,1)$, so 3 becomes 2. At position 6 the inputs
are still $(3,1,0)$, so 2 stays 2. On the next step they are
$(2,1,0)$, so 2 becomes 3. Both paths thus go from $23$ to $22$
to $32$ together. Since $F$ follows the arrows backwards and fixes
the first word, and $B$ fixes the last, there are exactly three states.
\end{example}
\end{samepage}

We distinguish invariance of the full sequence, invariance of its
periodic background, and reflection symmetry of the background's
zero set $P$. The last property means $P=\kappa-P$ for some
residue $\kappa$ on the period circle.

Reverse mex fixes $G$ exactly when it fixes the background and
the pre-period is empty (Proposition~\ref{prop:fixedperiodic}).
In this case $P$ has reflection symmetry
(Theorem~\ref{thm:losingreflection}). The converse fails in
Example~\ref{ex:three}. There $P=\{0,1,2,7\}=2-P$ modulo 12,
yet $B$ changes both occurrences of 3. A fixed background can
also have an asymmetric losing set (Example~\ref{ex:asymmetrictail}).

We call a triple \emph{primitive} if $\gcd(a,b,c)=1$.
For primitive triples with $a\ge2$, Corollary~\ref{cor:completeinvariance}
gives an arithmetic test for $BG=G$.
The fixed cases include the additive games $c=a+b$ and the inert
games, in which adding $c$ to $\{a,b\}$ leaves the sequence unchanged.

To describe all mixed updates, join high positions by the directed
move edges between them. On a period circle of any natural tail,
both updates preserve the positions of 0 and 1. The high graph
consists of paths and even cycles. Only paths with an even number of
vertices change. On each such path, the colors 2 and 3 exchange
places on a suffix. We call this a \emph{suffix flip}.
The operator $B$ extends the flipped suffix by one vertex until
the whole path has flipped. The operator $F$ shortens it by one
until none remains. Paths of equal length move together.
Theorems~\ref{thm:product} and~\ref{thm:naturaltail} give the
reachable states and the two actions in integer coordinates.

In the non-additive $b+c$ branch, defined by condition (T2) of
\cite[Definition~19]{pure} and recalled in
Definition~\ref{def:admissible}, these rules also hold at the
origin on the half-line. The lengths can be read from the gaps
between losing positions (Corollary~\ref{cor:preturns}).
There are at most two distinct even lengths. Write them as $2m$
and $2(m+n)$, with $n=0$ for one length and $m=n=0$ for none.
Corollary~\ref{cor:main} and Proposition~\ref{prop:harmonic} give
\[
 |\Orb(G)|=(2m+1)(2n+1).
\]
Only $a,b$ and the residue $\rho=c\bmod(a+b)$ enter the calculation.

Outside this branch, the boundary can change the orbit even when
the circular orbit consists of one state. Appendix~\ref{app:boundaryfamily}
gives arbitrarily large finite orbits over a single background.
Theorem~\ref{thm:infinitenatural} gives an infinite orbit for
$\{2,5,11\}$.

One reverse update also detects the end of the pre-period. Let
$X$ be the natural sequence or the output of a \emph{seed}, a
list of values at $-c,\ldots,-1$ used only during generation.
Theorem~\ref{thm:onebit} shows that $X$ and the indicator $J_X$
of positions where $BX$ differs from $X$ have the same least
pre-period length. If $X$ differs from its periodic background, their
future inputs agree at the last disagreement.
Exactly one of their current values equals the mex of these inputs.

\emph{Related work.}
I proposed reverse mex for three-move subtraction games and
presented the study of mex and reverse-mex orbits at Waseda
University on March 20, 2026 \cite{talk}. In May, Larsson, Miyadera and I
\cite[Definition~8, Theorem~3 and Section~4.1]{pass} defined this
property for subtraction games, proved it for a family of additive
games and proposed a test based on returns to losing positions.

In the abstract for my September 9 talk at JCDCG$^3$
\cite[Section~1 and Conjecture~1]{restricted}, I defined reverse mex
for impartial games by taking mex over the positions that can move
to $x$, assuming this set is finite. The three-move conjecture there
concerns eventual invariance.
McBee's recent preprint \cite[Theorems~2.2--2.5 and~3.1]{mcbee}
addresses the same reverse-mex property and return test, including
a single reverse update and the additive case. Here we study the
mixed orbit and prove both directions of the return test in
specified purely periodic branches (Section~\ref{sec:branchreturns}).

We use v2 of \emph{Purely Periodic Three-move Subtraction Games}
\cite{pure} for explicit color formulas and v3
\cite[Lemma~48 and Theorem~54]{purerevision} for the reverse outcome
recurrence and the pure-periodicity classification. The latter
uses @jangsa's necessity argument \cite[Section~8 and reference~8]{purerevision}.

In a second JCDCG$^3$ abstract \cite[Theorem~1 and Conjecture~1]{construction},
I recovered the high colors in purely periodic games by counting
how many $a$-steps lead back to the start of a high run. Write
$L$ for this count. For pre-period length $q$, I conjectured that each high $a$-run starting at or
after $q+a$ begins with 2. I also claimed that the parity of $L$
would then give every high value from $q$ onward.
Section~\ref{subsec:phase} shows why this inference can fail when
a run crosses the boundary.

My earlier pure-periodicity results \cite{pure,purerevision}
give equality of outcome and Grundy periods in purely periodic games.
Low's recent paper \cite[Theorems~1.1, 7.1 and B.2]{low}
establishes equality of the least eventual periods for ordinary
games with at most three moves, reconstructs sufficiently late
Grundy values and describes the high graph for three moves.
Here we determine the mixed dynamics and obtain an exact record
of the pre-period length, even for arbitrary seeds.

The path updates derived here are discrete stop operators
\cite{stop}. Their abstract state space can also be obtained
as a block-sum quotient of the binary memory model of Tan,
Baras and Krishnaprasad \cite[Section~3.2]{tan}.
Our argument derives this structure from mex, constructs the
operator words directly, computes path lengths and analyzes the boundary.

Sections~\ref{sec:operators}--\ref{sec:arithmetic} give the invariance
test and solve the admissible $b+c$ case. Section~\ref{sec:structure}
treats natural tails and reflection. Section~\ref{sec:seed} and
Appendix~\ref{app:boundaryfamily} examine boundary effects,
including finite and infinite orbits.

\section{Reverse-mex invariance and lower-color supply}\label{sec:operators}
Let $Q$ be the vertex set of a directed graph whose outgoing and incoming
neighborhoods are finite. Write
\[
M(x)=\{y:x\longrightarrow y\},\qquad I(x)=\{y:y\longrightarrow x\}.
\]
For a labeling $X:Q\to\N$, put
\[
FX(x)=\mex\{X(y):y\in M(x)\},\qquad
BX(x)=\mex\{X(y):y\in I(x)\}.
\]
Both operators update all
vertices simultaneously, and composition acts from right to left.
A labeling $g$ with $Fg=g$ is proper along every move edge:
its endpoints have different colors. We write
\[
\Orb(g)=\{Wg:W\in\{F,B\}^*\},
\]
for the mixed orbit, including the empty word. We use the same notation for the
orbit of an arbitrary initial labeling. In particular, $Bg$ denotes
one simultaneous update.

\needspace{8\baselineskip}
\begin{samepage}
\begin{proposition}\label{prop:basic}
Pointwise, $FBX\le X$ and $BFX\le X$. Suppose now that $Fg=g$.
Then $Bg\le g$, and
\begin{equation}\label{eq:supply}
Bg=g\quad\Longleftrightarrow\quad
\begin{gathered}
\text{for every $x\in Q$ and integer $0\le j<g(x)$,}\\
\text{there is $y\in I(x)$ with $g(y)=j$}.
\end{gathered}
\end{equation}
\end{proposition}
\end{samepage}
\begin{proof}
If $y\in M(x)$, then the input set for $BX(y)$ contains $X(x)$, so $BX(y)\ne X(x)$. Thus $X(x)$ is missing from the inputs for $FBX(x)$, which proves the first inequality. Reversing the arrows proves the second. Substitute $Fg=g$ in $BFg\le g$. Proper coloring excludes $g(x)$ from its incoming neighbors; equality of the mex is therefore exactly supply of every smaller color.
\end{proof}
This does not imply $BX\le X$ for arbitrary $X$, or monotonicity of $B^tg$.

For a finite word $w$, the notation $w^\omega$ means infinite
repetition. A half-line labeling is \emph{eventually $p$-periodic}
if $p\ge1$ and $X(x+p)=X(x)$ for all $x\ge q$ for some $q\ge0$.
It is \emph{purely periodic} if this holds with $q=0$.
The least such $q$, over all periods, is its pre-period length.

For a subtraction game on $\N$, $M(x)$ contains only legal predecessors, whereas $I(x)=\{x+s:s\in S\}$. On the circle $\Z/p\Z$ define
\[
F_pX(x)=\mex\{X(x-s):s\in S\},\quad
B_pX(x)=\mex\{X(x+s):s\in S\},
\]
with residues read modulo $p$. Repeated residues are counted once.
We write $\Orb_p(U)$ for the orbit of a circular word $U$ under $F_p,B_p$.
We use the same letter for a $p$-periodic labeling and its word on
$\Z/p\Z$ when the domain is clear. This convention does not identify
$F$ with $F_p$ at the half-line boundary. A circular fixed labeling
is an algebraic mex solution; no terminating game interpretation on
the circle is required. We prove separately below when the circular
and half-line mixed orbits agree.

For a forward fixed labeling, condition~\eqref{eq:supply} requires
lower-color supply after reversing every edge, without a permutation
of the vertices.

\begin{proposition}[Reverse-mex invariance excludes a pre-period]\label{prop:fixedperiodic}
Let $S$ be a nonempty finite set of positive integers. An eventually
$p$-periodic labeling $X$ on $\N$ satisfies $BX=X$ if and only if
it is the periodic extension of a circular $B_p$-fixed labeling.
In particular, for the natural Grundy sequence,
\[
BG=G\quad\Longrightarrow\quad G\text{ is purely periodic}.
\]
\end{proposition}
\begin{proof}
Let $U$ be the periodic extension of the tail of $X$, aligned with
its absolute positions. If $BX=X$, periodicity of the inputs far
enough to the right gives $B_pU=U$ on all residues; hence $BU=U$
on $\N$. If $X\ne U$, let $z$ be their last differing position.
All inputs at $z+s$, $s\in S$, agree, so
$X(z)=BX(z)=BU(z)=U(z)$, a contradiction. Conversely, periodic
extension commutes with $B$ and therefore preserves invariance.

For a finite subtraction set with largest move $c$, natural
values are at most $|S|$. A length-$c$ window therefore has finitely
many possibilities and determines the next window once all moves
are legal. Hence the natural sequence is eventually periodic. This proves
the assertion for $G$. Example~\ref{ex:three} is purely periodic
and is not $B$-fixed.
\end{proof}
Thus a nonempty pre-period is already an obstruction to $BG=G$;
the circular tail may nevertheless be fixed. Section~\ref{sec:seed}
bounds the time needed to remove this discrepancy.

\section{Fixed branches and the admissible \texorpdfstring{$b+c$}{b+c} branch}\label{sec:class}
We first prove invariance in the inert $a+b$ branch, the admissible
$a+c$ branch and the additive case. For the admissible $b+c$ branch,
we will instead locate the low colors that control changes on high paths.

On a circle, increasing $a$-order means following $x\mapsto x+a$.
A high $a$-run is a maximal string of high positions in this order.
Except for the additive case in Proposition~\ref{prop:addfixed},
this section assumes
\begin{equation}\label{eq:standing}
2\le a<b<c,\qquad \gcd(a,b,c)=1,\qquad c\ne a+b.
\end{equation}
Write $h=a+b$ for the base period and $\rho=c\bmod h$ for
the residue in $[0,h)$. We use $b=ka+e$, $0\le e<a$, as in
\cite{purerevision}. In the run calculation it is convenient to put
$\eta=k-1$, so $b-a=\eta a+e$. Thus even $\eta$ corresponds to
odd $k$, and odd $\eta$ to even $k$.
We use integer intervals $[u,v)=\{u,\ldots,v-1\}$ and
$[u,v]=\{u,\ldots,v\}$. For subsets of a circle, write
$E+t=\{x+t:x\in E\}$ and
$E\pm H=\{x\pm y:x\in E,\ y\in H\}$, with addition and
subtraction taken modulo the length of the circle. We use $E\setminus H$ for set difference.
In the base pattern below, the circle is $\Z/h\Z$.
We use the two-move description in
\cite[Proposition 7, Remark 9 and Lemma 10]{pure}.
Call the $h$-periodic word of $\{a,b\}$ the \emph{base word}.
Its $P$-positions have residue set
\[
Z=\bigcup_{j=0}^{\lfloor\eta/2\rfloor}[2ja,(2j+1)a)
\]
with the extra interval $[(\eta+1)a,(\eta+1)a+e)$ when $\eta$ is odd.
The positions of value 1 form $Z+a$. The residues $x$ for which
both $x$ and $x+a$ lie outside $Z$ are exactly those one $a$-step
before a 2. They form the interval
\[
\Lambda=\begin{cases}[(\eta+1)a,(\eta+1)a+e)&\eta\text{ even},\\
[\eta a+e,(\eta+1)a)&\eta\text{ odd}.\end{cases}
\]
The positions of value 2 are therefore $\Lambda+a$, all at least $b$.
For example, $(a,b)=(3,8)$ gives $h=11$, $\eta=1$, $e=2$,
and the base word $00011100211$. Its sets are
\[
Z=\{0,1,2,6,7\},\qquad \Lambda=\{5\},\qquad \Lambda+a=\{8\}.
\]
We use this base word again for $S=\{3,8,10\}$ below.

\subsection{Fixed cases}
Besides the $b+c$ test below, the admissibility tests of
\cite[Definition 19]{pure} are
\begin{align*}
\text{(T0)}\qquad &Z\cap(Z+\rho)=\varnothing,\\
\text{(T1)}\qquad &Z\cap[0,b-a)\cap\bigl(Z+(b-a-\rho)\bigr)=\varnothing.
\end{align*}
All sets in these tests are read modulo $h$.
Condition (T0) defines the inert branch. Condition (T1) makes $a+c$ admissible.

\begin{proposition}[Fixed periodic branches]\label{prop:fixedbranches}
Let $2\le a<b<c$, $\gcd(a,b,c)=1$, and $c\ne a+b$.
If (T0) or (T1) holds, then the natural
sequence satisfies $BG=G$. Consequently its full half-line
$F,B$ orbit is a singleton.
\end{proposition}
\begin{proof}
Under (T0), $G$ is the two-move word of $\{a,b\}$ with period
$a+b$ \cite[Proposition~25]{pure}. The future $a,b$ inputs are
the past $b,a$ inputs on this circle. Their mex is $G(x)$, and
proper coloring prevents the extra $c$ input from changing it.

Under (T1), $G$ has period $p=a+c$ from the origin, and
$G(x)=3$ implies $G(x-a)=2$ on this circle
\cite[Proposition 18, Theorem 23, Lemma 40, Theorem 42 and the proof of Corollary 43]{pure}.
Every nonzero position has a future zero by pure periodicity of
the zero set \cite[Lemma~48]{purerevision}. We use the following
observation on the circle. Ferguson's pairing gives
$G(y)=0\iff G(y+a)=1$ \cite[Lemma~1, p.~164]{Ferguson}.
If $G(x)\ge2$, then $G(x-a)\ne0$. A future zero at $x-a+s$
therefore supplies a future 1 at $x+s$.
Finally, if $G(x)=3$, then $G(x+c)=G(x-a)=2$.
This supplies every smaller color, so \eqref{eq:supply} gives
$BG=G$ on the half-line.
\end{proof}

\emph{Location of the high pairs under (T1).}
The construction in \cite{pure} gives a more precise description.
On the circle of length $p=a+c$, the last $a$ positions $[c,p)$
form the \emph{seam} and contain no zero. Below $c$ every high
position has base value 2 and a low $a$-predecessor. Since the
seam is followed in $a$-order by $[0,a)$, all high runs are
singletons or pairs $2,3$. By Ferguson pairing, each such pair lies
between a 1 and a 0 in $a$-order. The preceding 1 follows a 0,
so the two zeros are four $a$-steps apart.
More precisely, for $0\le u<a$,
\[
 G(c+u)=3\quad\Longleftrightarrow\quad
 (\rho+u-a)\bmod h\in \Lambda+a.
\]
Indeed, the test says that $G(c+u-a)=2$. This excludes both 1
and 2 at $c+u$ by pairing and proper coloring. The reverse
implication follows from the run description. Whenever the test holds,
\begin{equation}\label{eq:ca-pair-range}
 2a-b\le u<3a-b.
\end{equation}
To see this, put $r=\rho+u-a$. If $b\le2a$, then $\Lambda+a=[2a,h)$ and
either $\rho=0$ or $b\le\rho<h$ \cite[Proposition~26]{pure}.
In the first case $r+h=b+u\ge2a$. In the second,
$r\ge2a$ gives $u\ge3a-\rho>2a-b$. In both, $u<a\le3a-b$.
For $b>2a$, the residue classification \cite[Theorem~27]{pure}
forces $a\mid\rho$ if $a\mid b$, contrary to primitivity.
Otherwise it gives $\rho=b$ or $b-2a$.
The former is inert and gives no 3. In the latter case $r=b-3a+u<b$,
so membership requires $r<0$ since $\min(\Lambda+a)\ge b$.
Thus $2a-b\le0\le u<3a-b$. In fact $b=2a+e$ here, and
$r+h\in[2a+e,3a)$ gives $u<a-2e$.

For $x=c+u$ of value 3, \eqref{eq:ca-pair-range} puts the future
$b$ inputs at $x$ and $x-a$ in $[a,2a)$ and $[0,a)$, respectively,
at residues $u+b-a$ and $u+b-2a$. They have values 1 and 0.
The future $a,c$ inputs give $\{0,2\}$ and $\{1,3\}$, respectively.
At an unpaired 2 they give $\{0,1\}$, since its $a$-predecessor
is 1 and its $a$-successor is 0.

Since $c\equiv-a\pmod p$, a high pair forms a directed two-cycle.
This illustrates a distinction used below. A \emph{run} follows
$a$-steps, whereas a \emph{path component} takes all move edges
between high vertices into account. A run of two vertices here
is fixed by both updates.

The invariance of natural additive games is also addressed
by McBee \cite[Theorem~3.1]{mcbee}. Our proof in the primitive
range uses my static color formulas in \cite{pure}.
Section~\ref{sec:seed} gives an additive seed output that fails
invariance.

\begin{proposition}[Additive natural fixed points]\label{prop:addfixed}
Let $S=\{a,b,a+b\}$ with $2\le a<b$ and $\gcd(a,b)=1$.
Its natural sequence satisfies $BG=G$, so its full half-line
orbit is a singleton.
\end{proposition}
\begin{proof}
Write $c=a+b$ and choose a period $p$ of the natural sequence,
whose pure periodicity is given by \cite[Corollary 43]{pure}.
On $\Z/p\Z$, put $W_i=\{x:G(x)=i\}$ and $P=W_0$.
The circular color formulas of \cite[Corollary 46]{pure} are
\[
W_1=P+a,\qquad W_2=P-b,\qquad
W_3=(P+a-b)\setminus P.
\]
Proper coloring excludes $G(x)$ from every future option.
It therefore suffices to supply all smaller colors.
If $G(x)=1$ and neither $G(x+a)$ nor $G(x+b)$ is 0,
the recurrence at $x+c$ makes $G(x+c)=0$.
If $G(x)=2$, then $G(x+b)=0$ and $G(x+c)=1$ by the
first two color formulas.
If $G(x)=3$, the third formula gives $G(x+b)=1$.
Proper coloring excludes $G(x+a)=3$, and $W_1=P+a$ excludes
$G(x+a)=1$ since $x\notin P$. Thus $G(x+a)$ is 0 or 2.
The recurrence at $x+c$ gives
\[
G(x+c)=\mex\{1,G(x+a),3\},
\]
the other member of $\{0,2\}$.
All three smaller colors are therefore supplied.
The case $G(x)=0$ follows from properness alone.
Thus $BG=G$ at every nonnegative position.
\end{proof}

\needspace{12\baselineskip}
\subsection{The \texorpdfstring{$b+c$}{b+c} branch}

\begin{samepage}
\begin{definition}[Admissible $b+c$ branch]\label{def:admissible}
A ruleset $S=\{a,b,c\}$ satisfying \eqref{eq:standing} belongs to the
\emph{admissible $b+c$ branch} if, modulo $h$,
\begin{equation}\label{eq:T2}
(\rho+\Lambda)\cap Z=\varnothing,\qquad
\bigl(\rho+([a,b)\setminus Z)\bigr)\cap\Lambda=\varnothing.
\end{equation}
These two exclusions form condition (T2) of \cite[Definition~19]{pure}.
\end{definition}
\end{samepage}
For the rest of this subsection, assume that $S$ belongs to the
admissible $b+c$ branch of Definition~\ref{def:admissible}.
Put $p=b+c$, and use canonical representatives $[0,p)$ on its circle.
The seam is now $[c,p)$. We record the static inputs from
\cite{pure} before checking reverse-mex supply.
\begin{itemize}
\item \emph{Periodicity and proper coloring.}
The sieve and construction in \cite[Proposition 18 and Theorem 23]{pure},
with the argument of \cite[Corollary 43]{pure}, give the natural
word $G$ with period $p$. Indeed, the sieve gives period $p$ for
$P$. Pairing gives the same period for the 1's, and the high runs
have the same starting points modulo $p$ and start with 2.
This uses the proof of the cited corollary, which works for the
chosen admissible period even when it is not the least.
For $0\le x<p$, use the representative $x+p\ge c$. All moves are legal there,
so the natural recurrence gives $F_pG(x)=G(x)$.
Thus the circular word is proper along every move edge.
\item \emph{The low-color sets.}
Write $P=G^{-1}(0)$, $A=G^{-1}(1)$, and $V=(P\cup A)^c$.
For a set $E$, write $\ind_E$ for its indicator, and put
$z(x)=\ind_Z(x\bmod h)$ for every integer $x$.
The sieve and static reconstruction give
\begin{equation}\label{eq:sieve}
\ind_P(x)=z(x)\ (0\le x<c),\quad
\ind_P(c+u)=z(c+u)(1-z(u))\ (0\le u<b),\quad A=P+a.
\end{equation}
\item \emph{The high positions.}
By \cite[Definition~39, Lemmas~40--41 and Theorem~42]{pure},
the high $a$-runs start with 2 and alternate. Below $c$ all high
vertices have base value 2, are at least $b$, and have an
$a$-predecessor of value 1.
\end{itemize}
We record a restriction on the base word along the first $a$
positions of the seam. We then locate the two low inputs that
control all high vertices.

\begin{samepage}
\begin{lemma}[The short boundary arc]\label{lem:arc}
Modulo $h$, $(\Lambda+a)-[0,a)\subseteq Z-\Lambda$. Consequently $(\rho+[0,a))\cap(\Lambda+a)=\varnothing$.
\end{lemma}
\end{samepage}
\begin{proof}
The empty case is immediate. Write $\Lambda=[\ell,\ell+w)$,
$1\le w\le a$, and choose $I=[\eta a,(\eta+1)a)$ for even
$\eta$, or $I=[(\eta-1)a,\eta a)$ for odd $\eta$.
In either case $I\subseteq Z$ and $\min I=2\ell+w-h$. Hence, as integer sets,
\[
(\Lambda+a)-[0,a)=[\ell+1,\ell+a+w)=(I-\Lambda)+h.
\]
Reducing modulo $h$ proves the inclusion. The first exclusion in
\eqref{eq:T2} gives $\rho\notin Z-\Lambda$, proving the consequence.
\end{proof}

\begin{samepage}
\begin{lemma}[High vertices have two low witnesses]\label{lem:witness}
For every $x\in V$,
\begin{equation}\label{eq:witness}
\{G(x-b),G(x+b)\}=\{0,1\}.
\end{equation}
There are no $b$- or $c$-edges between high vertices.
\end{lemma}
\end{samepage}
\begin{proof}
Since $p=b+c$, the $b,c$ inputs in either direction are
$x-b$ and $x+b$. These are distinct since $2b<p$.
Pairing gives $G(x-a)\ne0$ and $G(x+a)\ne1$.
Forward mex therefore supplies a zero at one of $x-b,x+b$.
By \cite[Lemma~48]{purerevision}, the nonzero position $x-a$
has a future zero at $x-a+s$ for some move $s$. Pairing gives
$G(x+s)=1$. This 1 must occur at the other $b$-neighbor.
\end{proof}

The two low witnesses are unchanged when high colors are recolored.
The next section uses this fact to describe all mixed updates.

\section{Closed high-color dynamics and mixed orbits}\label{sec:dynamics}
The next step is to turn low-color supply into a description of
the mixed orbit. We first work on a finite directed graph.
We show that the low colors stay fixed, identify the components
on which the high colors can change, and describe the action on
one component. We then apply this description to the admissible
$b+c$ branch, including the half-line boundary. Finally, we determine
which combinations of component states can be reached when all
components receive the same sequence of $F$ and $B$ updates.

\subsection{From low-color supply to one path}
With at most three inputs, the local calculation below explains
why a change between 2 and 3 can propagate through a vertex only
when 0 and 1 are already supplied.

\needspace{8\baselineskip}
\begin{samepage}
\begin{lemma}[Sensitivity]\label{lem:sensitivity}
For $u\ne v$ and a finite set $C$ of colors,
\[
\mex(C\cup\{u\})\ne\mex(C\cup\{v\})
\iff \mex C\in\{u,v\}.
\]
With at most three inputs, a single 2/3 change propagates precisely when the other inputs supply both 0 and 1.
\end{lemma}
\end{samepage}
\begin{proof}
Put $r=\mex C$. If $r\notin\{u,v\}$, both outputs are $r$. If $r=u$, only adjoining $u$ raises the mex above $r$; the case $r=v$ is symmetric. With at most two other inputs, $r\le2$, and $r=2$ means those inputs are exactly 0 and 1.
\end{proof}

Lemma~\ref{lem:sensitivity} motivates the following supply condition.
It allows arbitrary exchanges of 2 and 3 while keeping the low
positions fixed under either update.

\begin{samepage}
\begin{definition}[Two-sided supply]\label{def:supply}
Let $Q$ be the vertex set of a finite directed graph with both degrees
at most three, and let $g:Q\to\{0,1,2,3\}$ satisfy $Fg=g$.
We say that $g$ has \emph{two-sided supply} if, for every $x\in Q$,
each of $M(x)$ and $I(x)$ satisfies the following conditions:
\begin{enumerate}[(i)]
\item if $g(x)=0$, no neighbor has color 0;
\item if $g(x)=1$, some neighbor has color 0 and none has color 1;
\item if $g(x)\in\{2,3\}$, both colors 0 and 1 occur.
\end{enumerate}

Let $V=\{x:g(x)\ge2\}$ and let $\mathcal C(g)$ consist of all labelings agreeing with $g$ off $V$ and taking arbitrary values in $\{2,3\}$ on $V$.
\end{definition}
\end{samepage}

The class $\mathcal C(g)$ permits every high-color recoloring.
The orbit $\Orb(g)$ contains only the recolorings reached from
the fixed initial labeling $g$. We first prove closure for the
whole class and then describe the orbit on each high component.

\needspace{12\baselineskip}
\begin{samepage}
The \emph{high graph} is the
subgraph induced by $V$, with all move edges between its vertices.

\begin{theorem}[Closure and suffix flips]\label{thm:path}
Let $g$ have two-sided supply as in Definition~\ref{def:supply}.
Then $\mathcal C(g)$ is closed under $F$ and $B$. The high graph is a disjoint union of directed paths (including single vertices) and cycles.
Starting from $g$, cycles keep their initial alternating pattern
and odd paths are fixed by both operators. Every cycle has even
length. On an even path with $L$ vertices, number vertices so that
$v_j\to v_{j-1}$. The restrictions of states in $\Orb(g)$ to this
path are the initial alternating word with colors 2 and 3 exchanged
on a suffix of $t$ vertices, $0\le t\le L$, and
\begin{equation}\label{eq:clamp}
F(t)=\max(t-1,0),\qquad B(t)=\min(t+1,L).
\end{equation}
\end{theorem}
\end{samepage}
\begin{proof}
First, consider closure. At a low vertex, changing high labels
changes neither the required smaller colors nor the absence of
its own color, so both mex outputs retain its low color. At a high
vertex the input set contains 0 and 1 and at most one other label.
Its mex is therefore 2 or 3, proving closure.

Next, each high vertex has at most one incoming and one outgoing
high neighbor. A finite graph with these degree bounds is a union
of directed paths, isolated vertices, and cycles. A loop is
impossible since $Fg=g$ is proper. Opposite edges can form a
two-cycle and must not be discarded.

Finally, consider a path $v_1,\ldots,v_L$ and a labeling
$X\in\mathcal C(g)$. At $v_1$ all forward inputs are low and
both 0 and 1 occur. Thus $FX(v_1)=2$. At every other vertex the
only high input comes from $v_{j-1}$, so
$FX(v_j)=5-X(v_{j-1})$ for $2\le j\le L$.
Similarly, $BX(v_L)=2$ and $BX(v_j)=5-X(v_{j+1})$ for $1\le j<L$.
The equation $Fg=g$ makes the initial path word $2323\cdots$. An odd path starts and ends with 2, so it is fixed in either direction. On a cycle the same equation forces alternating colors and even length, and both updates preserve that phase.

On an even path, suppose the last $t$ vertices have flipped.
For $j>1$, the color at $v_j$ after $F$ differs from $g(v_j)$
exactly when the old color at $v_{j-1}$ differed from $g(v_{j-1})$.
The first vertex resets to 2. Thus $\max(t-1,0)$ vertices remain
flipped. Under $B$ the same test uses $v_{j+1}$ for $j<L$.
The last vertex resets to 2, which differs from its initial 3.
This gives $\min(t+1,L)$ flipped vertices, including when $t=0$
or $t=L$. Repeating $B$ reaches every suffix length.
\end{proof}
The length-four suffix flip proceeds as follows:
\[
2323\ \xrightarrow{B}\ 2322\ \xrightarrow{B}\ 2332\
\xrightarrow{B}\ 2232\ \xrightarrow{B}\ 3232.
\]
Here $F$ follows the arrows backwards, with $F(2323)=2323$
and $B(3232)=3232$. Thus this path has five states.
The odd word $232$ is fixed by both operations.
The step $2322\to2332$ increases a 2 to 3. Thus successive
reverse iterates need not decrease pointwise, even though
Proposition~\ref{prop:basic} gives $Bg\le g$ for the initial
forward fixed labeling.

\subsection{The admissible branch and returns to losing positions}
We now apply Theorem~\ref{thm:path} to the admissible $b+c$
branch prepared in Section~\ref{sec:class}. Besides identifying
the high components, we must check that the circle describes
updates at the origin of the ordinary half-line.
Here $p=b+c$. In the natural word $G$, the zeros form $P$, the ones
form $A=P+a$, and the high positions form $V$.

\needspace{9\baselineskip}
\begin{samepage}
\begin{theorem}[Closed orbit and half-line identification]\label{thm:arithmeticclosure}
Let $S$ belong to the admissible $b+c$ branch of
Definition~\ref{def:admissible}. The labelings agreeing with $G$ on
$P\cup A$ and taking arbitrary values in $\{2,3\}$ on $V$
form a class closed under both $F_p$ and $B_p$. The high graph consists exactly of maximal $a$-paths. Moreover the ordinary half-line and circular operators agree on every periodic extension of this class. Consequently their full orbits from $G$ are isomorphic, and
\[
BG=G\quad\Longleftrightarrow\quad
\text{every maximal $a$-path in $V$ has odd vertex count}.
\]
\end{theorem}
\end{samepage}
\begin{proof}
We check the supply of low colors on the circle, identify the high
paths, and then check the inputs lost at the origin.

Proper coloring excludes the current color in either direction.
Every vertex of color 1 has a forward zero by mex and a reverse
zero by \cite[Lemma~48]{purerevision}. At a high vertex,
\eqref{eq:witness} supplies both low colors in both directions.
Theorem~\ref{thm:path} therefore applies.

Next we identify the high components. Only $a$-edges remain high. Such a chain cannot wrap through $p$, because the wrapping successor lies in $[0,a)\subseteq P$. Thus there are paths and no high cycles.

It remains to compare the circular and half-line actions.
On a periodic labeling, $B=B_p$, and $F=F_p$ for $x\ge c$.
At $x<c$, originally low vertices retain their legal smaller-color
witnesses and the absence of their own color. An originally high
$x$ has $x\ge b$ and legal $a,b$ options of colors 1,0.
Its circular options are also low: its $a$-predecessor is 1 and
its $b,c$ options have colors 0,1 by Lemma~\ref{lem:witness}.
Thus both forward outputs are 2. Agreement on the closed class
now gives agreement for every mixed word. The final equivalence
follows from Theorem~\ref{thm:path}.
\end{proof}

For this class, let $E_V$ be the set of half-lengths of the even
maximal high paths. It can be read directly from $P$: in increasing
$a$-order, a gap between two zero positions consists of a 1 followed
by a high run. Here a return distance counts $a$-steps: $d$ steps
give displacement $da$ modulo $p$ and enclose $d-2$ high vertices.
The following formula makes this connection precise.

\begin{corollary}[Even path lengths from P-returns]\label{cor:preturns}
Let $S$ belong to the admissible $b+c$ branch of
Definition~\ref{def:admissible}, put $p=b+c$, and regard
$P=G^{-1}(0)$ as a subset of $\Z/p\Z$. For $w\in P$, define
\[
d(w)=\min\{j\ge1:w-ja\in P\}.
\]
Then
\[
E_V=\left\{\frac{d(w)}2-1:
 w\in P,\ d(w)\ge4\text{ is even}\right\}.
\]
In particular, $BG=G$ if and only if no such even return occurs.
\end{corollary}
\begin{proof}
Every $a$-orbit on the circle meets $P$: its positions form one
residue class modulo $\gcd(a,p)$, and $[0,a)\subseteq P$ meets
all these classes. Thus $d(w)$ exists. Between the preceding
$P$-position $w-d(w)a$ and $w$, the first successor has value 1
by $A=P+a$. Every remaining intermediate position is high:
it is not in $P$, and a value-1 position would have another
$P$-position immediately before it. These $d(w)-2$ vertices
form exactly one maximal high $a$-run, with the empty run allowed.
Conversely, every high run lies in one such gap.
By Theorem~\ref{thm:arithmeticclosure}, the nonempty runs are the
high paths. The displayed set therefore consists of the half-lengths
of the even paths.
The criterion for $BG=G$ follows from the same theorem.
\end{proof}

\subsection{Simultaneous updates and all reachable states}
The component description does not let us operate on each path
separately: one letter $F$ or $B$ acts on every path at once.
Equal-length paths therefore stay synchronized. Paths of different
lengths stop at different times, so their flip counts are related.
For example, on paths of lengths 2 and 4, $B^2$ gives flip counts
$(2,2)$, whereas $B^4$ gives $(2,4)$. The shorter path has already
stopped while the longer one continues to change.

It is therefore enough to record the flip count on the shortest
even paths and the extra flips at each successive length. For
lengths 2 and 4 the two examples above give $(2,0)$ and $(2,2)$
in these coordinates. We show that each difference can be chosen
independently within its bounds. Only Definition~\ref{def:supply}
is needed.

\needspace{14\baselineskip}
\begin{samepage}
\begin{theorem}[Reachable states and product coordinates]\label{thm:product}
Let $g$ satisfy the hypotheses of Theorem~\ref{thm:path}.
List the distinct even path lengths as $L_1<\cdots<L_r$, and set
$L_0=0$. All paths of length $L_i$ have the same number $t_i$ of
flipped vertices. Set $t_0=0$ and $A_i=L_i-L_{i-1}$. The reachable
vectors of differences are exactly those satisfying
\begin{equation}\label{eq:product}
d_i=t_i-t_{i-1}\in\{0,\ldots,A_i\}\quad(1\le i\le r).
\end{equation}
In these coordinates $B$ increases the first coordinate with $d_i<A_i$ by one, and $F$ decreases the first nonzero coordinate by one; if no such coordinate exists the state is fixed. Thus
\[
\Orb(g)\cong\prod_{i=1}^r\{0,\ldots,A_i\},\qquad
|\Orb(g)|=\prod_{i=1}^r(A_i+1).
\]
The empty product is a single state.
\end{theorem}
\end{samepage}
\begin{proof}
Equal-length paths have the same initial pattern and update rule
\eqref{eq:clamp}.
If $j$ is the first unsaturated difference coordinate, then
$L_i-t_i=\sum_{\ell=1}^i(A_\ell-d_\ell)$ vanishes for $i<j$ and is
positive thereafter, so $B$ increases only $d_j$. Similarly,
$t_i=\sum_{\ell=1}^i d_\ell$ shows that $F$ decreases only the first
nonzero coordinate. Thus the product is invariant and contains
the orbit of the all-zero vector.

To prove reachability, we first set the last difference and
then construct the target in the preceding coordinates. We use
induction with the additional requirement that the realizing
word has no self-loops. This ensures that the second construction
does not alter the last coordinate.

For $r=0$ take the empty word. For $r\ge1$, first apply
$B^{L_{r-1}+d_r}$. This fills the first $r-1$ coordinates, whose
bounds sum to $L_{r-1}$, and puts $d_r$ in the last coordinate.
Since $L_{r-1}+d_r\le L_r$, no step is wasted. Applying $F^{L_{r-1}}$
empties just the first $r-1$ coordinates.
Now use the induction hypothesis to reach $(d_1,\ldots,d_{r-1})$
from zero in the smaller system. Each letter changes a coordinate
there. Since the update scans coordinates in order, the same coordinate changes in the full system,
so the last coordinate stays at $d_r$. In right-to-left composition,
the realizing words are
\[
W_r(d_1,\ldots,d_r)
=W_{r-1}(d_1,\ldots,d_{r-1})F^{L_{r-1}}B^{L_{r-1}+d_r},
\qquad W_0=\mathrm{id}.
\]

Summation recovers the $t_i$ from the $d_i$. Each length occurs on
at least one path with distinct suffix states, so different vectors
give different labelings. Hence the product gives exactly the
state set and the stated count.
\end{proof}

We order states coordinatewise by their differences $d_i$. This makes the
state set a product of finite chains and hence a lattice. Every
nontrivial update changes one coordinate by one. Some grid edges
may be absent from the update graph, as Figure~\ref{fig:nine} illustrates.

\begin{corollary}[Fixed endpoints, reset times, and orbit symmetry]\label{cor:orbitduality}
Under the hypotheses of Theorem~\ref{thm:product}, put $D=L_r$ if $r>0$ and
$D=0$ otherwise, and let $g_+=B^Dg$. For a state $X$ with
coordinates $d_1,\ldots,d_r$, put $s(X)=\sum_i d_i$.
Then $g$ and $g_+$ are respectively the unique $F$-fixed and
$B$-fixed states in $\Orb(g)$, and
\[
 F^{s(X)}X=g,\qquad B^{D-s(X)}X=g_+.
\]
These are shortest words from $X$ to the respective endpoints,
even among mixed words in $F,B$. In particular, $F^D$ sends
the entire orbit to $g$, and $B^D$ sends it to $g_+$.
The coordinate map
\[
 \iota(d_1,\ldots,d_r)=(A_1-d_1,\ldots,A_r-d_r)
\]
is an involution of the orbit satisfying
\[
 \iota F=B\iota,\qquad \iota B=F\iota,
 \qquad \iota g=g_+.
\]
It has the unique fixed state $d_i=A_i/2$ and exchanges the
$F$- and $B$-labels of the action graph. The graph is strongly
connected and has an odd number of states. Finally,
\[
 Bg=g\quad\Longleftrightarrow\quad\Orb(g)=\{g\}
 \quad\Longleftrightarrow\quad r=0.
\]
\end{corollary}
\begin{proof}
Every $A_i$ is a positive even integer. By
Theorem~\ref{thm:product}, $F$ lowers $s$ by one unless all
coordinates vanish, while $B$ raises $s$ by one unless every
coordinate is saturated. Also $0\le s\le\sum_i A_i=D$.
This proves uniqueness of the endpoints, the displayed iterates,
and their minimality, since one update changes $s$ by at most one.
The coordinate complement exchanges the first nonzero coordinate
with the first unsaturated coordinate, proving the conjugacies.
Its fixed state has $d_i=A_i/2$ for every $i$.
Every state reaches $g$ by $F$, and $g$ reaches every state by
Theorem~\ref{thm:product}; hence the graph is strongly connected.
Its size is $\prod_i(A_i+1)$, an odd integer, including
the empty product. The final equivalences follow from the unique
endpoints and the product count.
\end{proof}

\needspace{14\baselineskip}
\begin{corollary}[Two lengths]\label{cor:rectangle}
Under the hypotheses of Theorem~\ref{thm:product}, suppose there are at
most two distinct even path lengths. Set $m=n=0$ if none occur.
Otherwise set $2m=L_1$ and $2n=L_r-L_1$, with $n=0$
for a single length. Use the difference coordinates $(d_1,d_2)$:
$d_1$ is the flip count on the shortest even path, and $d_2$ is the
additional flip count on the longest even path. Set $d_2=0$ for a single
length, and $(d_1,d_2)=(0,0)$ when there is no even path.
The states are exactly
\[
0\le d_1\le2m,\qquad 0\le d_2\le2n,
\]
with integer coordinates, and the updates are
\begin{align*}
B(d_1,d_2)&=\begin{cases}(d_1+1,d_2)&d_1<2m,\\
(2m,\min(d_2+1,2n))&d_1=2m,\end{cases}\\
F(d_1,d_2)&=\begin{cases}(d_1-1,d_2)&d_1>0,\\
(0,\max(d_2-1,0))&d_1=0.\end{cases}
\end{align*}
There are $(2m+1)(2n+1)$ states, and each is reached by
\[
X_{d_1,d_2}=F^{2m-d_1}B^{2m+d_2}g.
\]
If $m>0$, pure $B$ first stops after $2(m+n)$ steps, while the
first failure of $FB^{j+1}g=B^jg$ occurs at $j=2m$.
\end{corollary}
\begin{proof}
The coordinate description follows from Theorem~\ref{thm:product}.
On an even path of length $L$, the state $B^jg$ has $\min(j,L)$ flipped
positions. In particular, $B^{2m+d_2}g$ has flip counts $2m$ on
the shortest even path and $2m+d_2$ on the longest. Applying
$F^{2m-d_1}$ gives counts $d_1$ and $d_1+d_2$, as required.
The empty case uses the empty word.

If $m>0$, the longest even path first reaches its final state at
$j=2(m+n)$, which proves the stopping time. For $j<2m$, no even path
has saturated before the last $B$ step, so $F$ undoes that step.
At $j=2m$, the shortest even path has $2m$ flips in $B^jg$, but
$2m-1$ flips in $FB^{j+1}g$. This proves the first-failure claim.
\end{proof}
In these coordinates, Corollary~\ref{cor:orbitduality} reads
\[
 D=2(m+n),\qquad s(X_{d_1,d_2})=d_1+d_2,\qquad
 \iota(d_1,d_2)=(2m-d_1,2n-d_2).
\]
In particular, $Bg=g$ if and only if $m=n=0$.
The symmetry exchanges operator labels; it does not make the
operators inverse maps. For $m=n=1$, for example,
$B(2,0)=(2,1)$ but $F(2,1)=(1,1)$.

The displayed word is an explicit way to reach each state.
The total counts of $F$ and $B$ do not determine the result:
on a single even path, $FBg=g$ but $BFg=Bg\ne g$,
although both words use each operator once.

\section{Arithmetic classification of the even path lengths}\label{sec:arithmetic}
Corollary~\ref{cor:preturns} reads the high path lengths from $P$.
We now evaluate those lengths in terms of $(a,b,c)$, so that the
abstract orbit formulas become explicit. Through
Corollary~\ref{cor:main} we assume that $S$ belongs to the
admissible $b+c$ branch of Definition~\ref{def:admissible}.
Recall $h=a+b$ and $b-a=\eta a+e$, with $0\le e<a$.
Write $c=Kh+\rho$ with $K\in\N$ and $0\le\rho<h$. In the base word, $z$ marks
the zeros and $\Lambda+a$ gives the positions of value 2.
We will read off the even lengths and enter their halves in $E_V$.

\emph{High positions near the seam.}
We first derive a formula for the high positions in $[c-a,b+c)$.
It holds for $0\le e<a$, so it applies both to
Theorem~\ref{thm:table} and to the case $a\mid b$ in
Proposition~\ref{prop:harmonic}.
Every high vertex below $c$ is isolated from its $a$-predecessor and has color 2. Hence every nontrivial high path lies in $[c-a,b+c)$. Its successor at or beyond $b+c$ wraps to $[0,a)\subseteq P$.

For a condition $C$, write $\ind_C=1$ if $C$ holds and $0$ otherwise.
For $0\le r<a$, consider
\[
x_j=c+r+ja,\qquad -1\le j\le J(r)=\left\lfloor\frac{b-1-r}{a}\right\rfloor
=\eta+\ind_{r<e}.
\]
Let $\nu_j=\ind_V(x_j)$ mark whether $x_j$ is high. From \eqref{eq:sieve} and $A=P+a$ we obtain, with arguments of $z$ reduced modulo $h$,
\begin{equation}\label{eq:binary}
\begin{split}
\nu_{-1}&=\ind_{\Lambda+a}(\rho+r-a),\qquad \nu_0=1-z(\rho+r-a),\\
\nu_{2\ell-1}&=1-z(\rho+r+(2\ell-1)a)\quad(1\le2\ell-1\le J),\\
\nu_{2\ell}&=\nu_{2\ell-1}\quad(2\le2\ell\le J).
\end{split}
\end{equation}
The separate index ranges include an unpaired final odd index.
For $j\ge1$, the sieve and $A=P+a$ give
\[
\nu_j=1-z(x_j)\bigl(1-z(r+ja)\bigr)
      -z(x_j-a)\bigl(1-z(r+(j-1)a)\bigr).
\]
For $0\le r+ja<b$, the value $z(r+ja)$ is 1 for even $j$
and 0 for odd $j$. Substitution gives the last two lines of
\eqref{eq:binary}. At $j=0$, the base color at $c+r$ is low by Lemma~\ref{lem:arc}.
The sieve gives $c+r\notin P$,
and $x_0-a<c$ gives $\nu_0=1-z(c+r-a)$. The case $j=-1$ is
membership in the base value-2 set $\Lambda+a$.
In particular, $r=e$ uses $J=\eta$.
In the run lists below, $[j_0,J]$ is an inclusive integer index set,
so a nonempty run has $J-j_0+1$ vertices; position intervals remain
half-open. The derivation uses $c>b$ and $\rho=c\bmod h$, so it
also covers $K=0$.

For example, take $S=\{3,8,10\}$, using the base word for
$(a,b)=(3,8)$ above. The lists in \eqref{eq:binary} are as follows,
with each word read in the order of the listed positions.
\begin{center}
\small
\begin{tabular}{@{}ccccc@{}}
\toprule
$r$ & Positions $x_j$ & Color word & Indicator word & High-run indices\\
\midrule
$0$ & $7,10,13,16$ & $\mathtt{0101}$ & $\mathtt{0000}$ & $\varnothing$\\
$1$ & $8,11,14,17$ & $\mathtt{2323}$ & $\mathtt{1111}$ & $[-1,2]$\\
$2$ & $9,12,15$ & $\mathtt{123}$ & $\mathtt{011}$ & $[0,1]$\\
\bottomrule
\end{tabular}
\end{center}
Thus the high runs have lengths 4 and 2. These are the two paths
used in the nine-state orbit of Example~\ref{ex:nine}.

\begin{samepage}
\begin{theorem}[Even path lengths]\label{thm:table}
Let $S$ belong to the admissible $b+c$ branch of
Definition~\ref{def:admissible} with $a\nmid b$.
Table~\ref{tab:capacity} gives the admissible residues and the set
$E_V$ of distinct half-lengths of even maximal high paths, including
$E_V=\varnothing$ for $\rho=a$. There are at most two such lengths,
determined by $(a,b,\rho)$ alone.
\end{theorem}
\end{samepage}
\begin{table}[ht]
\centering\small
\begin{tabular}{@{}p{.16\linewidth}p{.42\linewidth}p{.34\linewidth}@{}}
\toprule
Case & Residue & $E_V$\\\midrule
$\eta=2t$ & $e\le\rho\le a$ & $\{t+1\}$ if $\rho<a-e$; empty otherwise\\[4pt]
$\eta=2t$ & $\rho=2ia+u$, $1\le i\le t$, $e\le u\le a$ & $\{i,t+1\}$ if $u<a$; empty if $u=a$\\[4pt]
$\eta=2t+1$ & $\rho=(2i-1)a+u$, $1\le i\le t+1$, $0\le u\le e$ & $\{i,t+1\}$ if $u>0$; empty if $u=0$\\[4pt]
$\eta=2t+1$ & $\rho=(2t+3)a+u$, $0\le u\le2e-a$ & $\{t+1,t+2\}$ if $u>0$; empty if $u=0$\\
\bottomrule
\end{tabular}
\caption{Even-path half-lengths in the admissible $b+c$ branch.
Here $\eta=k-1$, where $k=\lfloor b/a\rfloor$.
The last row exists only if $2e\ge a$.}\label{tab:capacity}
\end{table}
\begin{proof}
The admissible residues are given by \cite[Theorem~30]{pure}.
Using \eqref{eq:binary}, we now calculate the high runs.
In each list, $H=u+r$ selects the run of indices $j$ with $\nu_j=1$.
Read $[j_0,J]$ as empty if $j_0>J$. We first treat the second row,
then account for the extra initial vertex in the first row.
The two odd-$\eta$ rows share a single calculation.

\emph{Even $\eta$: the second row.} Let $\rho=2ia+u$, $1\le i\le t$, $e\le u\le a$, so that $\nu_{-1}=0$. Substitution in \eqref{eq:binary} gives the complete run list
\[
\begin{array}{c|c}
H<a &[0,J]\\
a\le H<a+e &[2t+1-2i,J]\\
H\ge a+e &\text{empty}.
\end{array}
\]
For $1\le 2\ell-1\le J$, the argument of $z$ in $\nu_{2\ell-1}$ is
$(2i+2\ell-1)a+H$. Setting $\ell=0$ in this expression gives the
argument in $\nu_0$.
Here $h=(2t+2)a+e$, and $Z$ consists of the blocks
$[2ja,(2j+1)a)$ for $0\le j\le t$.
Since $i\le t$ and $\ell\le t+1$, at most one subtraction of $h$
is needed. It gives
\[
 (2i+2\ell-2t-3)a+(H-e).
\]
If $H<a$, the argument lies in a block starting at an odd
multiple of $a$. This remains true after reduction because
$0\le H-e<a-e$. Thus $z=0$. If $H\ge a+e$, the reduced argument lies in $Z$.
Indeed, the offset from an even multiple of $a$ is $H-a$
before reduction and $H-a-e$ after reduction, both in $[0,a)$.

For $a\le H<a+e$, the argument lies in $Z$ for $i+\ell\le t$.
At $i+\ell=t+1$ it lies in $[h-e,h)$, outside $Z$.
For $i+\ell>t+1$ the reduced argument lies outside $Z$ as well,
since $a-e\le H-e<a$ and its block starts at an odd multiple of $a$.
Thus the first high index is $2(t+1-i)-1$. Each odd index and
its even successor have the same indicator when both are present,
by \eqref{eq:binary}.

The two possible runs have lengths
\[
J+1=2t+1+\ind_{r<e},\qquad
J-(2t+1-2i)+1=2i+\ind_{r<e}.
\]
In the first case the length is $2(t+1)$ exactly when $r<e$.
In the second it is $2i$ exactly when $r\ge e$.
If $u<a$, the choice $r=0$
realizes the first length, and any integer in
\[
[\max(e,a-u),\ \min(a,a+e-u))
\]
gives the second. For $e\le u<a$, both $e$ and $a-u$ are
strictly less than each of $a$ and $a+e-u$, so the interval
contains its integer left endpoint. If $u=a$, the first line is impossible and the second requires $r<e$, giving only odd length. This proves the second row.

\emph{Even $\eta$: the first row.} Write $\rho=u$, $e\le u<a$, $H=u+r$. Formula \eqref{eq:binary} gives respectively
\[
\begin{array}{c|c}
H<a-e &[0,J]\\
a-e\le H<a &[-1,J]\\
a\le H<a+e &\{2t+1\}\text{ if }r<e,\quad\varnothing\text{ if }r\ge e\\
H\ge a+e &\text{empty}.
\end{array}
\]
The extra initial value $\nu_{-1}=1$ occurs exactly in the second
line. For $H\ge a$, all paired indicators $\nu_{2\ell-1}=\nu_{2\ell}$ are
0. The only possible remaining 1 is at the final unpaired odd
index, as shown in the third line.
The first two runs have lengths $J+1$ and $J+2$, respectively.
Since $J=2t+\ind_{r<e}$, either can give even length $2t+2$:
the first when $r<e$, and the second when $r\ge e$.
If $u<a-e$, the choice $r=0$ realizes this length. If $u\ge a-e$,
the first line is impossible and $r\ge e$ forces $H\ge a$,
excluding the second. The singleton in the third line has odd
length, including when $t=0$. This proves the first row.

\emph{Odd $\eta$: the last two rows.} Write $\rho=(2i-1)a+u$,
with $1\le i\le t+1$, $0\le u\le e$ for the third row,
or $i=t+2$, $0\le u\le2e-a$ for the fourth row.
Put $H=u+r<a+e$. The complete run list is
\[
\begin{array}{c|c}
H<e &\text{empty}\\
e\le H<a &[2t+3-2i,J]\\
a\le H<a+e &[0,J].
\end{array}
\]
Here $h=(2t+3)a+e$. The argument of $z$ for $\nu_{2\ell-1}$ is
$(2i+2\ell-2)a+H$, with $\ell=0$ giving the argument for $\nu_0$.
The last block of $Z$ is $[(2t+2)a,(2t+2)a+e)$.
For $i\le t+1$ we have $\nu_{-1}=0$. When $H<a$, the arguments
before $\ell=t+2-i$ lie in full blocks of $Z$. At that index the
argument is $(2t+2)a+H$, so the indicator is 1 exactly when
$H\ge e$. For larger $\ell$ subtracting $h$ gives an odd multiple
of $a$ plus $H-e$, outside $Z$ exactly when $H\ge e$.
When $a\le H<a+e$, all the tested arguments lie outside $Z$,
both before and after reduction.

For $i=t+2$, the initial test at $\ell=0$ is already in the last
block or just past it. Thus $\nu_0=1$ exactly when $H\ge e$,
and $\nu_{-1}=1$ exactly when $e\le H<a$.
For $\ell\ge1$ the reduced argument is $(2\ell-1)a+H-e$,
giving the same test as for $\nu_0$. In both rows each even
index $j\ge2$ copies the preceding odd indicator.

The two nonempty runs have lengths
\[
J-(2t+3-2i)+1=2i-1+\ind_{r<e},\qquad
J+1=2t+2+\ind_{r<e}.
\]
The middle run has length $2i$ exactly when $r<e$,
and the last has length $2(t+1)$ exactly when $r\ge e$.
For $u>0$, these are realized by $r=e-u$ and $r=a-1$,
respectively. For $u=0$, neither even case occurs, including the
fourth row when $2e=a$. This proves the last two rows.
For each $r$, the list $x_{-1},\ldots,x_J$ contains at most one
high run. All remaining high components are singletons, so these
lists exhaust the even paths.

Finally, the overlap $\rho=a$ is inert. The extra move preserves the two-move word by \cite[Proposition 25]{pure}; all high $a$-components in that word are isolated. Hence $E_V=\varnothing$ there.
\end{proof}

\begin{samepage}
\begin{proposition}[The case $a\mid b$]\label{prop:harmonic}
If $b=ka$ with odd $k$, then $\Lambda=\varnothing$ and (T2) is automatic.
Every high path in this admissible $b+c$ branch has odd length $k$, so $BG=G$. If $k$ is even, there is no primitive admissible $b+c$ instance under \eqref{eq:standing}.
\end{proposition}
\end{samepage}
\begin{proof}
For odd $k$, $\eta=k-1$ is even, $e=0$, $\Lambda=\varnothing$, and $z$ has period $2a$. In \eqref{eq:binary}, $\nu_{-1}=0$ and $J=k-1$ for every $r$; all remaining $\nu_j$ are equal, since their tested arguments differ by multiples of $2a$. Thus a nonempty chain has exactly $k$ high vertices. For even $k$, the primitive exclusion is \cite[Proposition 61]{pure}. Its argument is that (T2) forces $a\mid\rho$, which with $b=ka$ forces $a\mid c$, contrary to primitivity and $a\ge2$.
\end{proof}

\needspace{12\baselineskip}
\begin{samepage}
\begin{corollary}[Explicit orbit size and invariance]\label{cor:main}
Under the hypotheses of Theorem~\ref{thm:table}, put $m=n=0$ if $E_V$ is empty, and otherwise put
\[
m=\min E_V,\qquad n=\max E_V-\min E_V.
\]
The full ordinary half-line orbit has $(2m+1)(2n+1)$ states with the actions and an explicit word reaching each state given by
Corollary~\ref{cor:rectangle}. Thus $BG=G$ exactly in the empty cases
of Table~\ref{tab:capacity}. The orbit size and the stopping time
under repeated applications of $B$ are independent of $K$.
\end{corollary}
\end{samepage}
\begin{proof}
Theorem~\ref{thm:arithmeticclosure} identifies the high components and transfers the entire orbit to the circle. Theorem~\ref{thm:table} gives at most two even lengths and their values. Apply Theorem~\ref{thm:product} and Corollary~\ref{cor:rectangle}.
\end{proof}

Together with Proposition~\ref{prop:harmonic}, this also determines
the full orbit from the return statistic in
Corollary~\ref{cor:preturns} throughout the admissible $b+c$ branch.

\needspace{14\baselineskip}
We now drop the $b+c$ assumption and combine the tests for all
branches from Section~\ref{sec:class}.

\begin{corollary}[A complete invariance test in the primitive range]
\label{cor:completeinvariance}
Let $2\le a<b<c$ and $\gcd(a,b,c)=1$. The natural sequence is
reverse-mex invariant exactly in the following cases:
\begin{enumerate}[(i)]
\item $c=a+b$;
\item $c\ne a+b$ and at least one of \textup{(T0)}, \textup{(T1)} holds;
\item $c\ne a+b$, \textup{(T2)} holds and $E_V$ is empty.
\end{enumerate}
In the last case, $E_V$ is given by Table~\ref{tab:capacity} and
Proposition~\ref{prop:harmonic}.
\end{corollary}
\begin{proof}
Proposition~\ref{prop:addfixed} settles the additive case.
Suppose $c\ne a+b$. By \cite[Definition~18 and Theorem~54]{purerevision}, $G$ is
purely periodic exactly when at least one of \textup{(T0)--(T2)}
holds. If none holds, Proposition~\ref{prop:fixedperiodic}
rules out $BG=G$.

If \textup{(T0)} or \textup{(T1)} holds, Proposition~\ref{prop:fixedbranches}
gives $BG=G$. Under \textup{(T2)}, Theorem~\ref{thm:arithmeticclosure}
gives $BG=G$ exactly when $E_V$ is empty. If $E_V$ is nonempty,
an even path changes under $B$ despite pure periodicity.
\end{proof}
This test concerns the entire half-line. A periodic tail can be
fixed even when the natural sequence has a pre-period.

\subsection*{Small orbits}
We return to the admissible $b+c$ branch for the four examples
in Table~\ref{tab:small}.
Path lengths count vertices and retain multiplicities in this table.
In the first row the only high word is $232$, so both operations
fix the natural sequence. The next two rows have two equal even
paths. They move together and give three and five states, respectively.
The third row follows the length-four suffix flip displayed in
Section~\ref{sec:dynamics}.

\begin{table}[ht]
\centering
\begin{tabular}{@{}ccccc@{}}
\toprule
$(a,b,c)$ & $p=b+c$ & High path lengths & $E_V$ & $|\Orb(G)|$\\
\midrule
$(2,3,6)$   & $9$  & $3$   & $\varnothing$ & $1$\\
$(3,4,8)$   & $12$ & $2,2$ & $\{1\}$       & $3$\\
$(3,10,14)$ & $24$ & $4,4$ & $\{2\}$       & $5$\\
$(3,8,10)$  & $18$ & $2,4$ & $\{1,2\}$     & $9$\\
\bottomrule
\end{tabular}
\caption{Small mixed mex orbits on the ordinary half-line. The displayed $p$ is a period;
minimality is not needed for the orbit calculation.}\label{tab:small}
\end{table}

\begin{figure}[ht]
\centering
\definecolor{orbitflipblue}{rgb}{0.08,0.30,0.62}
\newcommand{\orbitflip}[1]{{\color{orbitflipblue}\bfseries #1}}
\newcommand{\orbitword}[1]{{\fontsize{9.5}{11}\selectfont\ttfamily #1}}
\setlength{\unitlength}{1pt}
\begin{picture}(430,182)
\put(60,24){\makebox(0,0){$(0,0)$}}
\put(60,10){\makebox(0,0){\orbitword{000111002113202313}}}
\put(215,24){\makebox(0,0){$(0,1)$}}
\put(215,10){\makebox(0,0){\orbitword{00011100211320231\orbitflip{2}}}}
\put(370,24){\makebox(0,0){$(0,2)$}}
\put(370,10){\makebox(0,0){\orbitword{00011100211320\orbitflip{3}31\orbitflip{2}}}}
\put(60,90){\makebox(0,0){$(1,0)$}}
\put(60,76){\makebox(0,0){\orbitword{000111002113202\orbitflip{2}1\orbitflip{2}}}}
\put(215,90){\makebox(0,0){$(1,1)$}}
\put(215,76){\makebox(0,0){\orbitword{00011100211320\orbitflip{3}\orbitflip{2}1\orbitflip{2}}}}
\put(370,90){\makebox(0,0){$(1,2)$}}
\put(370,76){\makebox(0,0){\orbitword{00011100211\orbitflip{2}20\orbitflip{3}\orbitflip{2}1\orbitflip{2}}}}
\put(60,156){\makebox(0,0){$(2,0)$}}
\put(60,142){\makebox(0,0){\orbitword{000111002113\orbitflip{3}0\orbitflip{3}\orbitflip{2}1\orbitflip{2}}}}
\put(215,156){\makebox(0,0){$(2,1)$}}
\put(215,142){\makebox(0,0){\orbitword{00011100211\orbitflip{2}\orbitflip{3}0\orbitflip{3}\orbitflip{2}1\orbitflip{2}}}}
\put(370,156){\makebox(0,0){$(2,2)$}}
\put(370,142){\makebox(0,0){\orbitword{00011100\orbitflip{3}11\orbitflip{2}\orbitflip{3}0\orbitflip{3}\orbitflip{2}1\orbitflip{2}}}}
\put(84,156){\vector(1,0){107}}
\put(239,156){\vector(1,0){107}}
\put(137.5,171){\makebox(0,0){$B$}}
\put(292.5,171){\makebox(0,0){$B$}}
\put(191,24){\vector(-1,0){107}}
\put(346,24){\vector(-1,0){107}}
\put(137.5,39){\makebox(0,0){$F$}}
\put(292.5,39){\makebox(0,0){$F$}}
\multiput(53,36)(155,0){3}{\vector(0,1){28}}
\multiput(67,64)(155,0){3}{\vector(0,-1){28}}
\multiput(53,102)(155,0){3}{\vector(0,1){28}}
\multiput(67,130)(155,0){3}{\vector(0,-1){28}}
\multiput(40,50)(155,0){3}{\makebox(0,0){$B$}}
\multiput(80,50)(155,0){3}{\makebox(0,0){$F$}}
\multiput(40,116)(155,0){3}{\makebox(0,0){$B$}}
\multiput(80,116)(155,0){3}{\makebox(0,0){$F$}}
\end{picture}
\caption{The nine-state orbit for $S=\{3,8,10\}$. Each node shows
$(d_1,d_2)$ above the period word $X_{d_1,d_2}|_{[0,18)}$.
The coordinate $d_1$ increases upwards and $d_2$ to the right. Blue bold digits
are the entries flipped from the initial word $G$ at $(0,0)$.
Only action edges are drawn; the self-loops
$F(0,0)=(0,0)$ and $B(2,2)=(2,2)$ are omitted.}\label{fig:nine}
\end{figure}
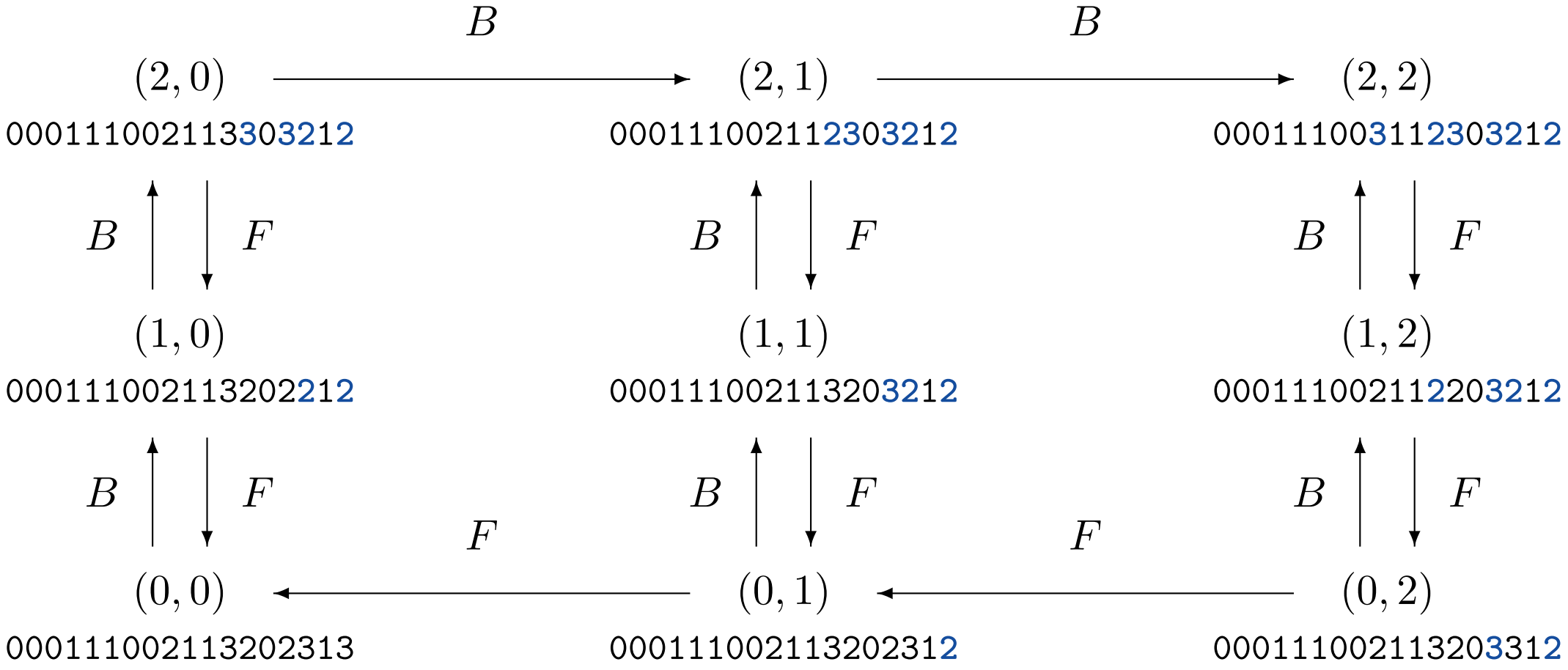

\needspace{9\baselineskip}
\begin{example}[A nine-state orbit]\label{ex:nine}
For $S=\{3,8,10\}$, the natural sequence has the period word
\[
G|_{[0,18)}=000111002113202313.
\]
The high paths, in increasing $a$-order, are $(12,15)$ and
$(8,11,14,17)$, with initial words $23$ and $2323$.
Here $(\eta,e,K,\rho)=(1,2,0,10)$ and
$E_V=\{1,2\}$, so $m=n=1$.
The length-two path has $d_1$ flipped positions, and the length-four
path has $d_1+d_2$. The nine states are
$(d_1,d_2)\in\{0,1,2\}^2$, with transitions shown in
Figure~\ref{fig:nine}. All other positions keep their values
$0$ or $1$.

Pure reverse iteration visits the five states
\[
(0,0)\longrightarrow(1,0)\longrightarrow(2,0)
\longrightarrow(2,1)\longrightarrow(2,2).
\]
The other four states are
\[
\begin{array}{ll}
FB^3G=X_{1,1},&F^2B^3G=X_{0,1},\\
FB^4G=X_{1,2},&F^2B^4G=X_{0,2}.
\end{array}
\]
For instance $FB^3G$ has path words $22$ and $2332$, and period
word $000111002113203212$. These mixed words exhibit every state
not visited by pure reverse iteration.
\end{example}

\needspace{260pt}

Independence from $K$ can also be seen in
$S=\{6,17,42\}$ and $\{6,17,65\}$.
Both have $\rho=19$, $\eta=1$, $e=5$ and $E_V=\{1,2\}$.
Their period blocks have lengths $59$ and $82$, but both orbits
have the transition graph in Figure~\ref{fig:nine}.

\subsection{Invariance and returns to losing positions}\label{sec:branchreturns}

We now apply our return statistic to condition (a) of
\cite[Section 4.1, Conjecture 1]{pass} in the purely periodic
branches of Section~\ref{sec:class}. The structure above gives
a direct proof of both implications. McBee also studies this
condition; his tail criterion \cite[Theorem~2.3]{mcbee} implies
sufficiency in these purely periodic branches.

\begin{corollary}[The P-return test for the periodic branches]
\label{cor:passreturns}
Let $2\le a<b<c$ and $\gcd(a,b,c)=1$, and suppose that
either $c=a+b$, or at least one of
(T0), (T1), and (T2) holds.
For any period $p$ of its natural sequence, let $P$ be its zero
set in $\Z/p\Z$ and put $d(w)=\min\{j\ge1:w-ja\in P\}$ for $w\in P$.
Then $BG=G$ if and only if
\begin{equation}\label{eq:passreturntest}
\text{for every }w\in P\text{ with even }d(w)\ge4,
\qquad w+c-a\notin P,\quad w+c-3a\in P.
\end{equation}
\end{corollary}
\begin{proof}
We check the return test separately in each branch, reusing only
the gap argument of Corollary~\ref{cor:preturns}.
In each branch the positions of value 1 form $P+a$. Thus two
successive $P$-positions enclose a 1 followed by a possibly empty
high $a$-run. Each nonempty run starts with 2 and alternates.
For the non-additive branches this follows from \cite[Theorem 42]{pure}.
In the additive case, each 3 has an $a$-predecessor of value 2
by \cite[Corollary 46]{pure}, and adjacent colors differ.
We may use the construction period in each branch, since changing
the period does not change the periodic extension or the return
distances. In the inert branch each high run has at most one
vertex, so no even return $d(w)\ge4$ occurs.

\needspace{5\baselineskip}
For the $a+c$ branch use $p=a+c$. As shown after
Proposition~\ref{prop:fixedbranches}, every high run is a singleton
or a pair. A qualifying return therefore has $d(w)=4$.
As $c\equiv-a\pmod p$, the tests become $w-2a\notin P$ and
$w-4a\in P$, both true by definition. Both branches are fixed
by Proposition~\ref{prop:fixedbranches}.

In the $b+c$ branch a qualifying return ends in the
high vertex $t=w-a$. Lemma~\ref{lem:witness} and
$c=-b$ modulo $p$ give $G(t+c)\in\{0,1\}$.
If it is 0, the first test in \eqref{eq:passreturntest}
fails. If it is 1, then $t+c-a=w+c-2a\in P$.
Since no two losing positions differ by $a$, this excludes $w+c-3a$
from $P$, and the second test fails. Thus the test holds
exactly when no qualifying even return exists, which
is equivalent to $BG=G$ by Corollary~\ref{cor:preturns}.

Finally let $c=a+b$. A qualifying gap has
$G(w-a)=3$. Every position of value 3 lies in $P+a-b$ by the
additive color formula. Hence $w+b-2a\in P$,
while $w+b\notin P$ by proper coloring.
These are the two tests, and $BG=G$ by
Proposition~\ref{prop:addfixed}.
\end{proof}

The reverse-mex property in \cite[Definition~8]{pass} concerns
the natural sequence on the whole half-line. The return test in
\cite[Section~4.1]{pass} uses indices reduced into the periodic part.
In Corollary~\ref{cor:passreturns} the sequences are purely periodic,
so reduction preserves every color. This proves the equivalence
in Conjecture~1 for the stated branches. In the additive case
the return condition is Conjecture~2. Patel \cite{patel} posted
an argument for this condition. McBee \cite[Theorem~3.1]{mcbee}
gives arguments for both the condition and half-line invariance
in the additive case.

For a general natural sequence, McBee
\cite[Theorems~2.3--2.5 and Remark~2.6]{mcbee}
gives an argument that the return condition suffices on the tail. A fixed tail need not give invariance on
the half-line (Example~\ref{ex:asymmetrictail}).
The counterexample to necessity in \cite[Theorem~2.5]{mcbee}
is a periodic forward-mex solution with Ferguson pairing.
For those moves, $\{3,4,6\}$, the natural sequence is
$(000111222)^\omega$, as one checks on the first nine positions
and the nine residues. Thus this example does not settle
necessity for natural tails.
We assert the equivalence with \eqref{eq:passreturntest} only under
the hypotheses of Corollary~\ref{cor:passreturns}.
For an arbitrary natural tail the criterion we use is the absence
of even path components (Theorems~\ref{thm:path} and~\ref{thm:naturaltail}).

\section{Circular tails, symmetry, and related finite models}\label{sec:structure}
The bound of two even lengths belongs to the admissible $b+c$
branch. The product description extends to the period circle of
every natural three-move sequence. We then distinguish coordinate
symmetry from spatial reflection and compare the update rules
with known finite hysteresis models.

\subsection{The circular orbit of any natural tail}
To apply the product description we need two-sided supply.
We first show that every nonzero position has a future zero.
For natural sequences, pairing will then give a future 1 at each
high position.

\needspace{10\baselineskip}
\begin{lemma}[Reverse outcome recurrence on a circle]\label{lem:circlenor}
Let $S=\{a,b,c\}$ with $0<a<b<c$, let $p\ge1$, and let
$P\subseteq\Z/p\Z$ satisfy
\[
 P=(\Z/p\Z)\setminus\bigcup_{s\in S}(P+s).
\]
Then
\[
 P=(\Z/p\Z)\setminus\bigcup_{s\in S}(P-s).
\]
The moves need not have distinct residues modulo $p$.
\end{lemma}
\begin{proof}
We reproduce the inclusion--exclusion argument of
\cite[Lemma~48]{purerevision} on the circle.
No move joins two elements of $P$, so $\bigcup_s(P-s)$ is contained
in $P^c$. Let $H=P^c\setminus\bigcup_s(P-s)$. In the
inclusion--exclusion formulas for the two unions, the single terms
cancel by translation, and so do the pair terms, since
\[
 ((P+s)\cap(P+t))-(s+t)=(P-t)\cap(P-s).
\]
Thus
\[
 |H|=\left|\bigcap_s(P+s)\right|
       -\left|\bigcap_s(P-s)\right|.
\]
If $x$ belongs to the first intersection, then $x-t\in P$ for all
$t\in S$. Hence $x+s-t\notin P$ for every $s,t\in S$.
The assumed forward recurrence now gives $x+s\in P$ for all $s$,
so the first intersection is contained in the second.
It follows that $|H|\le0$, and hence $H=\varnothing$.
Inclusion--exclusion indexes the three moves separately, so the
argument also covers repeated residues.
\end{proof}

The reverse outcome recurrence above is the one established
in my previous paper \cite[Lemma~48]{purerevision}.
Low \cite[Section~6 and Lemma~6.1]{low} explicitly applies
that inclusion--exclusion argument to the eventual outcome period.
His Corollary~6.2 and Theorem~B.2 also give the supply of both low
colors and the path and cycle decomposition on the eventual
outcome circle. McBee \cite[Theorem~2.2]{mcbee} likewise obtains
the reverse recurrence for periodic forward-mex words and, under
Ferguson pairing, restricts changes in one reverse update to $3\to2$.
Using the recurrence and pairing, we describe the full mixed orbit
for any tail period, not just one reverse update.

\begin{theorem}[All natural three-move tails]\label{thm:naturaltail}
Let $G$ be the natural sequence of any three-move game
$S=\{a,b,c\}$ with $0<a<b<c$. Choose a tail period $p$ and let
$U$ be the tail word in absolute phase on $\Z/p\Z$.
Then $U$ has two-sided supply. In particular, the high graph is a
disjoint union of directed paths and even cycles.
The full circular orbit and both actions are given by
Theorems~\ref{thm:path} and~\ref{thm:product}. If the distinct
positive even path lengths are
$L_1<\cdots<L_r$, with $L_0=0$, then
\[
 |\Orb_p(U)|=\prod_{i=1}^r(1+L_i-L_{i-1}).
\]
\end{theorem}
\begin{proof}
Taking representatives far enough into the tail gives $F_pU=U$,
hence forward supply and proper coloring. By Lemma~\ref{lem:circlenor}
every nonzero vertex has a future zero. Ferguson's pairing for the natural sequence
gives $U(y)=0\iff U(y+a)=1$ on the circle
\cite[Lemma~1, p.~164]{Ferguson}. If $U(x)\ge2$, then
$U(x-a)\ne0$. A future zero at $x-a+s$ thus gives $U(x+s)=1$.
This proves two-sided supply.
The graph and orbit conclusions follow from
Theorems~\ref{thm:path} and~\ref{thm:product}.
\end{proof}

On any period circle, $r$ distinct even path lengths require
at least $2+4+\cdots+2r=r(r+1)$ vertices, so $r(r+1)\le p$.
If $p$ is the least eventual period, then also $p\le4^c$,
since a window of $c$ consecutive values determines the next one.

\needspace{9\baselineskip}
\begin{corollary}[A fixed periodic background]\label{cor:actail}
In Theorem~\ref{thm:naturaltail}, let $p$ be the least eventual
Grundy period. If $p\mid a+c$, then $B_pU=U$ even if $G$ has a
positive pre-period. Thus the periodic extension satisfies
\[
 U(x)=\mex\{U(x+a),U(x+b),U(x+c)\}\qquad(x\in\Z).
\]
\end{corollary}
\begin{proof}
Work modulo $a+c$, also a tail period, so all three moves are
distinct. By Theorem~\ref{thm:naturaltail}, both directions supply
0 and 1 at each high vertex, leaving room for at most one high
neighbor in each direction. Since $c\equiv-a$, high vertices
separated by $a$ form a directed two-cycle.

If $x,x+b$ were both high, their $b$ edge would exclude such a
cycle at either endpoint. Thus $x+a,x+b+a$ would be low.
Neither could be 1 by Ferguson's pairing, giving two zeros joined
by a $b$ edge. This contradicts proper coloring. Only isolated
vertices and two-cycles remain, so Theorem~\ref{thm:path} gives
invariance. Reducing modulo $p$ may repeat inputs but leaves
their mex unchanged.
\end{proof}

\needspace{6\baselineskip}
We use the pairing only for natural sequences. Under the hypothesis
of Corollary~\ref{cor:actail}, Proposition~\ref{prop:fixedperiodic}
gives $BG=G$ exactly when the pre-period is empty.
For $\{3,6,10\}$ the period is $13=a+c$ and the pre-period has
length 12 (Example~\ref{ex:bitnatural}). Thus reverse mex fixes
the background but changes $G$.

\begin{example}[Three distinct even path lengths]\label{ex:threeevenlengths}
For $S=\{9,58,69\}$, the natural sequence has least pre-period $330$
and least eventual period $127$. Write $U$ for its tail on
$\Z/127\Z$ in absolute phase. The even high paths are
\[
 (49,58),\quad(61,70),\quad(84,93,102,111),\quad
 (65,74,83,92,101,110).
\]
The remaining high paths have lengths $1,1,1,1,5$, and there are no
high cycles. Thus the distinct even lengths are $2,4,6$, giving
\[
 |\Orb_{127}(U)|=(1+2)(1+4-2)(1+6-4)=27.
\]
To verify the example, start with the empty word and apply the
legal recurrence through position 525. The first repeated window
of length 69 starts at 457 and first occurred at 330. A repeated
window determines all subsequent values, so these first occurrences
give the least pre-period and period. Use the resulting block at
its absolute residues to trace the high paths.
The program \nolinkurl{verify_tail_examples.py} in the ancillary
directory \nolinkurl{anc/} records
the prefix and $U$ in \nolinkurl{tail_certificate.json} and
enumerates all 27 circular states. Thus the two-length bound does
not extend to all natural tails.
\end{example}

\subsection{Spatial reflection and the fixed case}
The involution in Corollary~\ref{cor:orbitduality} was defined
from path coordinates. We now ask when it comes from a reflection
of the underlying positions. On a circle,
$R_{\kappa}X(x)=X(\kappa-x)$ gives $B_p=R_{\kappa}F_pR_{\kappa}$.
Thus reflection sends an $F_p$-fixed word to a $B_p$-fixed word,
but $B_pg$ need not equal $R_{\kappa}g$. The following condition realizes
the coordinate involution by a reflection with colors 0 and 1
exchanged.

\begin{proposition}[Spatial realization of orbit symmetry]\label{prop:reflection}
Let $p\ge1$, let $Q=\Z/p\Z$, and let $a,\kappa\in Q$.
Suppose a subtraction set $S$ has at most three distinct
move residues, and write $F,B$ for its circular operators.
Suppose $Fg=g$, with $g:Q\to\{0,1,2,3\}$, and
\[
 P=\{g=0\},\qquad A=\{g=1\}=P+a,\qquad P=\kappa-P.
\]
Here $a$ is any shift satisfying $A=P+a$; it need not be a move residue.
Let $\sigma$ interchange $0,1$ and fix $2,3$, and define
$CX(x)=\sigma(X(\kappa+a-x))$. Then $\mathcal C(g)$ is closed
under $F,B$, $C$ preserves this class, and $CFC=B$ on it.
If the high graph has no cycles, let $D$ be its largest even path
length, with $D=0$ if there is no even path. Then $C$ restricts
to the involution $\iota$ of Corollary~\ref{cor:orbitduality}.
In this case,
\[
 B^Dg=Cg,\qquad Bg=g\quad\Longleftrightarrow\quad Cg=g.
\]
\end{proposition}
\begin{proof}
The equation $Fg=g$ gives $Q\setminus P\subseteq P+S$.
Applying the reflection $x\mapsto \kappa-x$ sends this inclusion to
$Q\setminus P\subseteq P-S$, supplying a reverse zero at
every nonzero vertex. Put $V=Q\setminus(P\cup A)$.
The reflection $x\mapsto \kappa+a-x$ exchanges $P,A$ and
preserves $V$. Applying it to $V\subseteq P+S$ gives
$V\subseteq A-S$, supplying a reverse one at every high vertex.
Forward supply follows from $Fg=g$, and proper coloring excludes
the same low color in either direction. Thus
Definition~\ref{def:supply} and Theorem~\ref{thm:path} apply.

The map $C$ preserves the prescribed low colors and arbitrary
high colors. At a low vertex both updates fix the prescribed
color. At a high vertex both low colors are supplied, so
interchanging 0 and 1 does not change the high mex output;
the reflection exchanges the incoming and outgoing inputs. This proves
$CFC=B$ on this class. No commutation of mex with arbitrary
color permutations is being used.

Reflection reverses each high path onto a path of the same length.
On an odd path it preserves the initial alternating phase. On an
even path of length $L$, reversing the word with a suffix of $t$
flips gives the word with $L-t$ flips. Equal lengths synchronize,
so on the product coordinates $C$ is exactly $d_i\mapsto A_i-d_i$.
With no cycles these are all high components. The final statements
follow from Corollary~\ref{cor:orbitduality}.
\end{proof}

Reflection of $P$ alone is insufficient for invariance:
Example~\ref{ex:three} has $P=\{0,1,2,7\}=2-P$ but $BG\ne G$.
Cycles can retain a different phase: for $S=\{1,2,3\}$ and
$g=(0123)^\omega$, $Bg=g$ whereas $\sigma R_1g=(0132)^\omega$.
Thus the endpoint statement needs a condition on cycles;
absence of cycles is sufficient. The spatial interpretation
transfers to the half-line only when its actions have been identified
with the circular ones, as in Theorem~\ref{thm:arithmeticclosure},
since $x\mapsto \kappa-x$ does not preserve $\N$.

\needspace{10\baselineskip}
\begin{example}[A fixed tail without reflection symmetry]\label{ex:asymmetrictail}
For $S=\{3,16,18\}$, the natural sequence has least pre-period $24$
and least eventual period $34$. Its first $24$ values are
$000111000111000111222033$; its absolute-phase tail word is
\[
 U=0011120001110001112200311220331220.
\]
The recurrence through position $75$ verifies this description.
The circular word has least period $34$, and the discrepancy
$G(23)=3\ne U(23)=1$ verifies the least pre-period.
Its high paths have lengths $1,1,3,5$, so $F_{34}U=B_{34}U=U$.
Nevertheless, its losing set
\[
 P=\{0,1,6,7,8,12,13,14,20,21,27,33\}
\]
has no reflection symmetry $P=\kappa-P$. Indeed, its unique maximal
one-vertex run of consecutive residues is $\{27\}$.
A reflection preserving $P$ would therefore fix $27$, forcing
$\kappa=20$ modulo $34$. But it would then send $1\in P$ to $19\notin P$.
Here $BG\ne G$ by Proposition~\ref{prop:fixedperiodic}, since the
pre-period is positive.
\end{example}

\subsection{Reflection forced by half-line invariance}
Example~\ref{ex:asymmetrictail} shows why we need the reverse recurrence
throughout the initial segment. We now assume invariance on the
entire half-line
and ask only about reflection of the losing positions.
In the additive case this conclusion also agrees with McBee's
modular mirror lemma \cite[Lemma~4.3]{mirror}, which gives
$\kappa=p-c-1$ for the period used there. The argument below
covers this case as well.

\needspace{8\baselineskip}
\begin{theorem}[Reflection of the losing positions]\label{thm:losingreflection}
Let $G$ be the natural sequence of $S=\{a,b,c\}$, $0<a<b<c$.
If $BG=G$, then $G$ is purely periodic. For its least period $p$,
the set $P=\{x\in\Z/p\Z:G(x)=0\}$ satisfies
\[
                         P=\kappa-P
\]
for some $\kappa\in\Z/p\Z$.
\end{theorem}
\begin{proof}
Pure periodicity follows from Proposition~\ref{prop:fixedperiodic}.
It suffices to find a reflection for any period of the losing set.
Lift it to a common multiple of that period and $p$, then project
to $p$.
Dividing the moves by their gcd $d$ reduces the problem to primitive
triples. Indeed, repeating each letter of the reduced word $d$ times
commutes with both updates, since every move preserves the residue
modulo $d$ and legality is unchanged on the block indices.
A reflection constant $\kappa$ for the reduced word lifts to
$d\kappa+d-1$.

We use the classification in \cite[Tables~1 and~2]{purerevision}.
For $a=1$, see Zhang \cite[Example~2.4 and Proposition~2.5]{zhang}
and, for odd $b$ and even $c$, Ho \cite[Theorem~4]{ho}.
Here are two ways to read off a reflection. First, if the increasing
list of losing positions has the form
\[
 w(n)=u n+\sum_j v_j\lfloor n/d_j\rfloor\qquad(n\ge0)
\]
with integer coefficients and positive integer denominators, extend
the formula to all integers. For a common multiple $M>0$ of the
denominators, $w(n+M)=w(n)+w(M)$, so reduction modulo $w(M)$
gives precisely the losing residues. Since
$\lfloor(-1-n)/d_j\rfloor=-1-\lfloor n/d_j\rfloor$, we obtain
\[
 w(-1-n)=-u-\sum_j v_j-w(n).
\]
In the rows used here, any term $\lfloor 2n/d\rfloor$ has even
$d$ and can be written as $\lfloor n/(d/2)\rfloor$.
This proves reflection for the additive rows with $a\ge2$ and
the $a+c$ rows with $b\le2a$ in Table~1 of that paper. It also
covers every row of its Table~2 ($a=1$) except the row with even
$b\ge4$ and $\rho=b-2$.

For the remaining cases use the losing indicator, with 1 for a loss
and 0 for a win. A circular word that can be cut into two palindromes
$XY$ has the required reflection. If $X$ starts at $t$, take
$\kappa=2t+|X|-1$. In particular, for palindromes $X,Y,R$ and
$m\ge0$, the two words
\[
                  (XY)^m XR,\qquad (XY)^m RY
\]
admit such a cut. The first starts with the palindrome $(XY)^m X$. In the
second, moving the final $Y$ to the front gives the palindrome
$Y(XY)^m$ followed by $R$.

Write $h=a+b$, $b=ka+e$ with $0\le e<a$ and $k=\eta+1$,
and $c=Kh+\rho$ with $0\le\rho<h$.
Use the palindromes
\[
 D_j(r)=(1^r0^{2a-r})^{j-1}1^r\quad(j\ge1),\qquad
 C_j=0^a(1^a0^a)^j\quad(j\ge0).
\]
For $k=2n-1$ the base indicator word is $H=D_n(a)T$, where
$T=0^{a+e}$. For $k=2n$ it is $H=(1^a0^a)^n1^e0^a$,
which becomes $C_n1^e$ on moving the last $0^a$ to the front.
This proves the inert case.

\emph{The shortened base block.}
The remaining $a+c$ row with $a\ge2$ has $b>2a$, $e>0$ and
$\rho=b-2a$. The exceptional $a=1$ row above has the same cut.
In each, the first $c$ letters come from the base and the next
$a$ letters are zeros. Thus the last of $K+1$ base blocks loses
one $1^a0^a$ pair. For odd $k$ the word is
$H^K D_{n-1}(a)T$. For even $k$, moving the last $0^a$ to the
front gives $(C_n1^e)^K C_{n-1}1^e$. Both have the second form
above, including $e=0$ in the exceptional row.

It remains to treat the admissible $b+c$ branch with $a\ge2$.

\emph{The $b+c$ rows with $e>0$.}
By Corollary~\ref{cor:main} we need only the empty entries for
$E_V$ in Table~\ref{tab:capacity}. We have already treated $\rho=a$.
By \eqref{eq:sieve}, we keep the base up to $c$ (exclusive).
In the last $b$ positions we keep a 1 at $c+u$ exactly when
\[
       u\bmod 2a\ge a,\qquad (\rho+u)\bmod h\in Z
       \qquad(0\le u<b).
\]
There are three cases.
\begin{enumerate}[(i)]
\item If $k=2n-1$, $e\le\rho<a$ and $\rho\ge a-e$, then
$\rho+b<h$. In the final block the initial interval $[0,\rho)$
is followed by the surviving intervals $[2ja,2ja+\rho)$ for
$1\le j<n$. The word is $H^K D_n(\rho)T$.
\item If $k=2n-1$ and $\rho=(2i+1)a$, $1\le i<n$, the part
before $\rho+u$ reaches $h$ completes a base block, since $\rho$
is an odd multiple of $a$. After that put $y=\rho+u-h$.
Then $0\le y<2ia$ and $u\equiv y+a+e\pmod{2a}$, so precisely
$[2ja,2ja+a-e)$ survives for $0\le j<i$.
The word is $H^{K+1}D_i(a-e)T$.
\item If $k=2n$ and $\rho=(2i-1)a$, then $2\le i\le n+1$,
with $i=n+1$ allowed only if $2e\ge a$. Again a base block
is completed. With $y=\rho+u-h$ we have $0\le y<2(i-1)a$ and
$u\equiv y+e\pmod{2a}$. The surviving intervals are
$[2ja+a-e,2ja+a)$ for $0\le j<i-1$. Together with the final
$1^e$ of the preceding block they give $i$ runs of length $e$
separated by $2a-e$ zeros. Moving the last $0^a$ to the front
gives $(C_n1^e)^K C_n D_i(e)$.
\end{enumerate}
Cases (i) and (ii) have the second palindrome form and (iii) has the first.

\emph{The $b+c$ rows with $e=0$.}
By Proposition~\ref{prop:harmonic}, $k=2n-1\ge3$. Write
$c=2ma+s$ with $0<s<2a$ and $s\ne a$ by primitivity.
In \eqref{eq:sieve} the base now repeats $1^a0^a$.
For $s<a$ the surviving $u$ lie in $[2ja-s,2ja)$ for $1\le j<n$,
giving $(1^a0^a)^m D_n(s)0^a$. For $s>a$ they lie in
$[(2j+1)a,(2j+3)a-s)$ for $0\le j<n-1$, giving
\[
         ((1^a0^a)^m1^a)\bigl(0^s D_{n-1}(2a-s)0^s\bigr).
\]
The former has the second palindrome form, and in the latter both
factors are palindromes. This exhausts the fixed cases.
\end{proof}

Thus Example~\ref{ex:three} disproves the converse, while
Example~\ref{ex:asymmetrictail} shows that fixing the circular tail
alone does not suffice. The reflection concerns $P$ only. The
cycle example after Proposition~\ref{prop:reflection} explains why
the phase of the high colors requires separate attention.

\subsection{Relation to finite hysteresis models}
Write $y_i=t_i-L_i/2$. Under the common increment $\delta=1$
for $B$ or $-1$ for $F$, the update is
\[
y_i'=\max\{-L_i/2,\min(y_i+\delta,L_i/2)\}.
\]
Scaling both $y_i$ and the input by $2/L_i$ gives the unit-threshold
stop operator of \cite[Section~2, Eq.~(2.1)]{stop}. On the orbit,
\[
F^jB^jF^j=F^j,\qquad B^jF^jB^j=B^j\qquad(j\ge1).
\]
To see the first identity, start with $t$ flips on
an even path. If $t\ge j$, the first $F^j$ removes $j$ flips and
$B^j$ restores them. If $t<j$, the first $F^j$ leaves zero flips.
The next $B^j$ adds at most $j$, so the final $F^j$ again leaves
zero. Replacing $t$ by $L-t$ on a path of length $L$ gives the
dual identity. Applied componentwise, these are the
return-point-memory relations of \cite[Eq.\ (1)]{xing}; they are
not identities on arbitrary labelings.

For $r\ge1$, the product is also an action-preserving quotient of
the reachable binary memory model of Tan, Baras and Krishnaprasad
\cite[Section 3.2, Propositions 3.1--3.2]{tan}.
Start from the all-zero string of $L_r$ bits.
Partition it into blocks of sizes $A_1,\ldots,A_r$ from
the right and let $d_i$ be their sums. Reading from the right,
$\mathrm{INC}$ changes the first 0 to 1 and $\mathrm{DEC}$ the
first 1 to 0, with saturation if none exists. The block-sum map
is onto the product and carries these operations to $B,F$.
This identifies the abstract state set in
Theorem~\ref{thm:product} with a quotient of their model.
Our derivation from mex also constructs words directly
in the unit steps $B$ and $F$ on the block sums.

The coordinatewise order need not coincide with the dynamic order
induced by $B$ \cite[Definition~2.9, Eq.~(2.16)]{mt}.
In the latter order, $X$ precedes $Y$ if $Y=B^jX$ for some $j\ge0$.
In Figure~\ref{fig:nine}, $(0,0)\le(0,1)$ coordinatewise, but
iteration of $B$ from $(0,0)$ fills the first coordinate before
changing the second. It never reaches $(0,1)$.
For $r=0$ or $1$ the two orders agree.

\section{Periodic tails and boundary effects}\label{sec:seed}
Theorem~\ref{thm:naturaltail} describes the circular orbit of every
natural tail. In the admissible $b+c$ branch, Theorem~\ref{thm:arithmeticclosure}
also identifies it with the half-line orbit. In general, several
half-line states may have the same circular image. We study how
$B$ removes boundary discrepancies, how one reverse update detects
the pre-period, and how $F$ can create infinitely many states.

We now allow any three-move set $S=\{a,b,c\}$ with $0<a<b<c$;
the admissibility assumption of Section~\ref{sec:class} is not
imposed. Here $F,B$ act on the ordinary half-line, and $p\ge1$
is any tail period, unrelated to the choice $p=b+c$ above.
For the explicit natural sequences below, $q$ and $p$ denote
the least pre-period length and least eventual period.

\subsection{Projection onto the periodic tail}
Let $X:\N\to\{0,1,2,3\}$ be eventually $p$-periodic.
Write $\pi_pX$
for the unique word on $\Z/p\Z$ agreeing with $X(x)$ for all
sufficiently large $x$, with the absolute phase retained.
For a circular word $u$, let $\widetilde u(x)=u(x\bmod p)$
denote its periodic extension to $\N$.

\needspace{13\baselineskip}
\begin{samepage}
\begin{proposition}[Periodic projection and reverse propagation]\label{prop:tail}
Both operators preserve eventual $p$-periodicity, and
\begin{equation}\label{eq:tailprojection}
\pi_p(FX)=F_p\pi_pX,\qquad \pi_p(BX)=B_p\pi_pX.
\end{equation}
Consequently $\pi_p$ maps $\Orb(X)$ onto $\Orb_p(\pi_pX)$
and preserves both actions.
If $q\in\N$ and $X(x)=\widetilde{\pi_pX}(x)$ for $x\ge q$, put
\[
\Delta_t=\{x\in\N:B^tX(x)\ne\widetilde{B_p^t\pi_pX}(x)\}.
\]
Then
\begin{equation}\label{eq:boundarypropagation}
\Delta_{t+1}\subseteq\bigcup_{s\in S}(\Delta_t-s)\cap\N,
\qquad \Delta_t\subseteq\{x\in\N:x<q-ta\}.
\end{equation}
In particular, $B^tX=\widetilde{B_p^t\pi_pX}$ for
$t\ge\lceil q/a\rceil$.
\end{proposition}
\end{samepage}
\begin{proof}
Write $u=\pi_pX$. If $X=\widetilde u$ on $[q,\infty)$,
then $FX=\widetilde{F_pu}$ on $[q+c,\infty)$, since all
three predecessors lie in that tail. Similarly
$BX=\widetilde{B_pu}$ whenever $x\ge0$ and $x+a\ge q$.
This proves preservation and \eqref{eq:tailprojection}.
Applying these identities to each finite word in $F,B$ proves
the orbit assertion: every circular state is the image of the
half-line state obtained by the same word.

If $x+s\notin \Delta_t$ for every $s\in S$, all future inputs
agree, and their mex values agree. This gives the first
inclusion in \eqref{eq:boundarypropagation}. Starting with
$\Delta_0\subseteq[0,q)$, each such step moves any remaining
discrepancy at least $a$ places to the left. Induction gives
the second inclusion, whose right side is empty when $ta\ge q$.
\end{proof}

The comparison uses the evolving background $B_p^t\pi_pX$;
it need not be fixed by $B_p$. The orbit projection need not
be injective. Moreover $F$ can create new discrepancies at the
origin, so the reverse propagation bound alone does not imply
that the full mixed orbit is finite. The half-line identification
in Theorem~\ref{thm:arithmeticclosure} rules out these additional
boundary states for its specified class.

For the natural sequence $G$ and any tail period $p$,
Proposition~\ref{prop:tail} gives a finiteness criterion.
Write $q(X)$ for the least pre-period length of $X$. Then
\[
 |\Orb(G)|<\infty\quad\Longleftrightarrow\quad
 \sup_{X\in\Orb(G)}q(X)<\infty.
\]
Indeed, all states retain period $p$ in their tails by
\eqref{eq:tailprojection}. Each tail agrees in absolute phase with
$X$ from $q(X)$ onwards, since two periodic extensions that agree
eventually agree everywhere. If $q(X)\le M$ for every state, the
first $M$ letters and
the circular projection determine $X$, giving at most $4^M|\Orb_p(\pi_pG)|$
states. The converse follows by taking a maximum. Thus, when
the orbit is finite, enumeration terminates if we represent each
state by its prefix of length $q(X)$ and its aligned periodic tail.

\begin{corollary}[Separating circular stopping and boundary erasure]\label{cor:stopping}
Let $X$ be eventually $p$-periodic with circular tail $u=\pi_pX$ and
$X=\widetilde u$ on $[q,\infty)$. Under repeated applications of $B$,
let $\tau$ be the first time the half-line word agrees everywhere
with its current periodic background. Let $D$ be the first time the
circular word is fixed by $B_p$. Thus
\[
 \tau=\min\{t\ge0:B^tX=\widetilde{B_p^tu}\},\qquad
 D=\min\{t\ge0:B_p^{t+1}u=B_p^tu\}.
\]
Set $D=\infty$ if no such circular iterate exists.
Proposition~\ref{prop:tail} ensures that $\tau$ is finite.
If $D<\infty$, the first time that iteration of $B$ alone takes
$X$ to a $B$-fixed state is
\[
 T=\min\{t\ge0:B^{t+1}X=B^tX\}
   =\max(D,\tau),\qquad \tau\le\lceil q/a\rceil.
\]
In particular, $T>D$ implies $q\ge a(T-1)+1$.
\end{corollary}
\begin{proof}
Proposition~\ref{prop:tail} gives the bound on $\tau$.
Once the half-line word agrees with its current periodic background,
this agreement persists under $B$. Circular invariance also persists.
Thus $B^{\max(D,\tau)}X$ is fixed. Conversely, if $B^tX$ is fixed,
its projection is fixed, so $t\ge D$. Proposition~\ref{prop:fixedperiodic}
makes $B^tX$ the periodic extension of that projection, so $t\ge\tau$.
This proves the equality.
If $T>D$, then $T=\tau\le\lceil q/a\rceil$; since $q$
is an integer, $q\ge a(T-1)+1$ follows.
\end{proof}
If no iterate of $u$ under $B_p$ is fixed, no iterate of $X$
under $B$ is fixed, by projection. The formula then holds with
$D=T=\infty$. The two processes run concurrently.
Unlike the distance in Corollary~\ref{cor:orbitduality}, $T$ here
does not minimize over mixed words in $F$ and $B$.

Reverse iteration removes the discrepancy with the moving periodic
tail from right to left. Forward iteration has a complementary effect:
the legal boundary at the origin determines an increasing prefix of
the natural word. The next proposition records this fact without any
periodicity assumption.

\begin{proposition}[Forward convergence from the origin]\label{prop:forwardfront}
For a nonempty finite positive subtraction set with least move $a$,
let $G$ be its natural Grundy word. Every nonnegative integer
labeling $X$ satisfies
\[
 F^tX(x)=G(x)\qquad(0\le x<ta).
\]
The only periodic point of the operator $F$, meaning a labeling
$Y$ with $F^dY=Y$ for some $d>0$, is $G$.
Consequently every finite forward $F$-orbit reaches $G$.
\end{proposition}
\begin{proof}
We induct on $t$. There is nothing to prove when $t=0$.
If $x<(t+1)a$, every legal
predecessor $x-s$ satisfies $0\le x-s<ta$. The induction
hypothesis makes its value equal to $G(x-s)$, and their mex
is $G(x)$. This proves the displayed formula.
If $F^dY=Y$ with $d>0$, choose $n$ with $nda>x$ to get
$Y(x)=F^{nd}Y(x)=G(x)$ for each $x$. Thus $Y=G$.
If a forward orbit is finite, some iterate repeats. It then reaches
a periodic point, which must be $G$.
\end{proof}
Convergence is pointwise: Theorem~\ref{thm:infinitenatural} and
Example~\ref{ex:infiniteseed} show that no finite iterate need equal
$G$.

\needspace{15\baselineskip}
\begin{example}[Five boundary states above one circular state]\label{ex:boundaryfive}
For $S=\{2,4,7\}$, the natural sequence and its aligned periodic
background are
\[
G=00112203(102)^\omega,\qquad U=(021)^\omega,
\qquad q=8,\quad p=3.
\]
On the circle of length 3 we have $F_3U=B_3U=U$.
The complete half-line orbit consists of the following five
words. Each row gives the first eight values; all rows agree
with $U(x)$ for $x\ge8$.
\begin{center}
\begin{tabular}{@{}ccll@{}}
\toprule
State & Prefix & $F$-image & $B$-image\\\midrule
$Y_0=U$ & \texttt{02102102} & $Y_1$ & $Y_0$\\
$Y_1$   & \texttt{00102102} & $Y_2$ & $Y_0$\\
$Y_2$   & \texttt{00112102} & $Y_3$ & $Y_1$\\
$Y_3$   & \texttt{00112202} & $Y_4$ & $Y_1$\\
$Y_4=G$ & \texttt{00112203} & $Y_4$ & $Y_1$\\
\bottomrule
\end{tabular}
\end{center}
The table can be checked directly. For $F$, it suffices to check
$0\le x<15$: at $x\ge15=8+7$ every input lies in the common
periodic tail, and the output is $F_3U=U$. For $B$, check
$0\le x<6$; at $x\ge6=8-2$ every input lies in that tail,
and each listed $B$-image agrees there with $U$.
The table therefore gives a closed set. Its identity $FY_4=Y_4$
identifies $Y_4$ with the natural word by uniqueness of the legal
recurrence. The last 3 occurs at position 7 and the tail contains
no 3, so the least pre-period is $q=8$; the three distinct symbols
of $U$ give least period $p=3$.
Finally, $B^2G=U$ and $F^iU=Y_i$ for $0\le i\le4$ prove
that every listed state is reachable from either endpoint.
Thus $\Orb(G)=\Orb(U)$ has five states on the half-line,
whereas $\Orb_3(\pi_3U)$ has one state.
Already $FU(1)=0\ne U(1)=2$ shows the effect of omitting
negative predecessors.
\end{example}
This is the case $a=2$, $\rho=K=1$ of
$S=\{a,2a,3aK+\rho\}$. Propositions~\ref{prop:boundaryfamily}
and~\ref{prop:smallrho} in Appendix~\ref{app:boundaryfamily}
give the full orbit for $K\ge1$ and $0<\rho<a$. It has $2K+3$
states. When $2\rho\ge a$ the background is independent of $K$
for fixed $a,\rho$, so one circular state can support arbitrarily
large finite boundary orbits.

\subsection{Detecting the entire pre-period by one bit}\label{subsec:onebit}
Low \cite[Corollary~8.1]{low} bounds the difference between the
Grundy and outcome pre-periods of a natural three-move game.
We use a different binary sequence that records the Grundy
pre-period exactly, even for seed outputs.

A \emph{seed} for a finite move set $S$ specifies nonnegative integer
labels at $-c,\ldots,-1$, where $c=\max S$. Its output $X$ is generated
at $n\ge0$ by taking the mex of all predecessors $n-s$, including the
specified negative positions. Every output lies in
$\{0,\ldots,|S|\}$. The last $c$ outputs form a finite state, so $X$ is
eventually periodic. The natural sequence is also eventually periodic.
A seed output need not be fixed by the ordinary half-line operator $F$.
Nevertheless, for either kind of output,
\[
 X(n)\ne X(n+s)\qquad(n\ge0,\ s\in S),
\]
because the forward recurrence at $n+s$ includes $X(n)$.

For any eventually periodic word $Y$, write $q(Y)$ for its least
pre-period length. Its periodic background is extended in the
\emph{absolute phase}: if $Y$ has period $p$ from $q=q(Y)$, put
\[
 U_Y(n)=Y\bigl(q+((n-q)\bmod p)\bigr)\qquad(n\in\Z),
\]
where the residue lies in $\{0,\ldots,p-1\}$.
The extension retains absolute phase, so $U_Y(q)=Y(q)$.
This extension is independent of the chosen eventual period, and
\begin{equation}\label{eq:lastbackgrounddifference}
 q(Y)=1+\max\bigl(\{-1\}\cup\{n\ge0:Y(n)\ne U_Y(n)\}\bigr).
\end{equation}
Indeed, two periodic words that agree sufficiently far to the right
agree everywhere, by shifting through a common multiple of their
periods. Hence any period that starts earlier for $Y$ would make $Y$
agree with this same background earlier.

Define the reverse-mex discrepancy indicator by
\[
 J_X(n)=\begin{cases}1,&X(n)\ne BX(n),\\0,&X(n)=BX(n).\end{cases}
\]
The background may itself fail reverse-mex invariance. We therefore
compare $J_X$ with the periodic indicator $J_U$, where $U=U_X$,
rather than looking only for the last nonzero value of $J_X$.

The reverse outcome recurrence in Lemma~\ref{lem:circlenor}
also implies a relation between the two triple intersections
of the periodic zero set, recorded by McBee
\cite[Theorem~2.2(1)]{mcbee}. We use this local consequence to
detect the last disagreement with the background, even for
arbitrary seeds.

\begin{theorem}[A one-bit record of the pre-period]\label{thm:onebit}
Let $S=\{a,b,c\}$ with $0<a<b<c$, and let $X$ be its natural
Grundy sequence or the output of any seed. Then
\begin{equation}\label{eq:bitpreperiod}
 q(J_X)=q(X)
 =1+\max\bigl(\{-1\}\cup
       \{n\ge0:J_X(n)\ne J_U(n)\}\bigr),
 \qquad U=U_X.
\end{equation}
\end{theorem}
\begin{proof}
If $X$ differs from its background, we must show that the last
difference changes the indicator. At that position the two words
have identical future inputs.

The periodic word $U$ satisfies the forward recurrence on the circle:
choose representatives far enough into the tail that all predecessors
are nonnegative and agree with $U$. In particular, it is proper along
move edges, and its zero set satisfies Lemma~\ref{lem:circlenor}.

Put $q=q(X)$. For $n\ge q$, the current value and all future inputs
of $X$ agree with $U$, so $J_X(n)=J_U(n)$. If $q=0$, both indicators
are periodic from the origin and the claim follows.
Suppose $q>0$ and put $n=q-1$. By
\eqref{eq:lastbackgrounddifference}, $v=X(n)$ and $u=U(n)$ differ.
Their common future color set is
\[
 C=\{X(n+s):s\in S\}=\{U(n+s):s\in S\}.
\]
Both $u$ and $v$ lie outside $C$ by properness. All these colors lie
in $\{0,1,2,3\}$, so $1\le |C|\le2$. If $|C|=2$, the two missing
colors are exactly $u,v$. Exactly one is $\mex C$, and hence
$J_X(n)\ne J_U(n)$.

It remains to treat $C=\{i\}$. If $i>0$, none of the three values
$U(n+s)$, $s\in S$, is zero. The reverse zero recurrence gives $u=0=\mex C$.
If $i=0$, all three successors in $U$ are zero. We recall why
all three predecessors must then be zero as well
\cite[Theorem~2.2(1)]{mcbee}. Fix $t\in S$. For every $s\in S$, the position
$n-t+s$ is a predecessor of the zero position $n+s$, so it is nonzero.
The reverse zero recurrence at $n-t$ then gives $U(n-t)=0$.
All three predecessors of $n$ therefore have value $0$, and the
forward recurrence gives $u=1=\mex C$.
In either singleton case, $J_U(n)=0$ and $J_X(n)=1$.
Thus the indicators differ for the last time at $q-1$.
Their periodic background is $J_U$, so applying
\eqref{eq:lastbackgrounddifference} to $J_X$ proves the result.
\end{proof}

For a natural three-move sequence or a three-move seed output,
$BX=X$ makes $J_X$ identically zero, so $q(X)=0$.
This recovers the implication $BX=X\Rightarrow q(X)=0$ of
Proposition~\ref{prop:fixedperiodic} for these outputs.

\begin{example}[The zero set can settle earlier]\label{ex:bitnatural}
The natural sequences for two three-move sets are
\[
\begin{array}{c|l}
 S&G\\\hline
 \{3,6,10\}&000111222033(1002110221032)^\omega\\
 \{3,6,11\}&000111222003(110221002)^\omega.
\end{array}
\]
For both, the zero indicator has least pre-period $6$, whereas
$q(G)=q(J_G)=12$. Their least eventual Grundy periods are $13$ and
$9$, respectively. In the first game $13=a+c$, so
Corollary~\ref{cor:actail} gives $J_U=0$. Direct evaluation gives
the same conclusion for the second game. In both games,
$J_G(n)=1$ exactly at $n=5,8,11$. At the last differing position,
\[
 G(11)=3,\qquad U(11)=2,\qquad
 (G(11+a),G(11+b),G(11+c))=(0,1,1).
\]
Thus the indicator detects the final high-color discrepancy after
the zero pattern has already settled. The displayed words satisfy
the ordinary recurrence for $0\le x<q+p+c$. The equal length-$c$
windows starting at $q$ and $q+p$ then certify the tails. Testing divisors of the displayed
periods and the last differences from the absolute backgrounds gives
the stated least periods and pre-periods.
\end{example}

Here 6 and 12 count positions in the respective pre-periods.
The stopping time in Corollary~\ref{cor:stopping} counts applications
of $B$. We next show what can go wrong with four moves.
\begin{example}[Four moves can hide the last discrepancy]\label{ex:bitfour}
For $S=\{4,9,11,12\}$, the natural sequence is
\[
 G=00001111022213330204
   (10100101131022213340203)^\omega.
\]
It has $q(G)=20$ and least eventual period $23$, but
\[
 \{n\ge0:J_G(n)\ne J_U(n)\}=\{2,6\},\qquad q(J_G)=7.
\]
At $n=19$, the current colors are $G(19)=4$ and $U(19)=3$.
Their common future tuple is $(0,1,1,0)$, whose mex is $2$.
Both current colors therefore violate reverse mex, and the bit fails
to distinguish them. The recurrence checks for $0\le n<55$,
including equal length-$12$ windows starting at $20$ and $43$,
certify the infinite word. This example prevents extending
Theorem~\ref{thm:onebit} to arbitrary four-move games.
\end{example}

The indicator need not preserve the least spatial period or
determine the output. For $S=\{1,2,3\}$, the word
$(0123)^\omega$ has period $4$, while its indicator is constant.
For $S=\{1,3,5\}$, the seeds $00101$ and $00102$, read at
$-5,\ldots,-1$, give $2(10)^\omega$ and $3(10)^\omega$.
These different outputs have the same indicator, equal to $1$ only
at $0$. The theorem records each output's last difference from its
own periodic background; it does not record the last difference
between arbitrary outputs with the same background.

These finite checks are reproduced by the ancillary program
\begin{center}
\nolinkurl{reverse_mex_preperiod_verify.py}.
\end{center}

\subsection{High-color phase near the junction}\label{subsec:phase}
A high $a$-run can start in the pre-period and continue into the
periodic tail. Its first color determines the colors on both sides.

For a high position $x$ of the natural word $G$, count how many
$a$-steps we can take backwards while staying high. As in
\cite[Definition 39]{pure}, this number is
\[
L_G(x)=\max\{k\in\N:ka\le x,\ G(x-ja)\ge2\ \text{for all }0\le j\le k\}.
\]
The first position of the run is
$v=x-aL_G(x)$. Adjacent high positions along an $a$-edge
have different colors by the mex recurrence, so
\begin{equation}\label{eq:headphase}
G(x)=2+\bigl((L_G(x)+\varepsilon(v))\bmod2\bigr),
\qquad \varepsilon(v)=G(v)-2\in\{0,1\}.
\end{equation}
For the purely periodic games covered by \cite[Theorem~42]{pure}
and \cite[Theorem~35]{purerevision}, each run starts with 2.
For general natural sequences, Low \cite[Theorem~6.3 and Eq.~(12)]{low}
determines the first color of sufficiently late runs from the outcomes.

\begin{example}[A high run starting with 3]\label{ex:headphase}
For $S=\{2,8,9\}$, direct verification of the natural
recurrence gives
\[
G=001100112230213001123(00112001122)^\omega,
\qquad q=21,\quad p=11.
\]
It suffices to check $x<41$; all later recurrence checks reduce
to the eleven tail residues. The tail word has prime length 11 and is not constant, so its
least period is 11. The last occurrence of 3 at position 20
proves minimality of $q$.
At the last pre-period position,
\[
G(20)=\mex\{G(18),G(12),G(11)\}
     =\mex\{1,2,0\}=3.
\]
Since $G(18)=1$, we have $L_G(20)=0$ and
$\varepsilon(20)=1$. The high option is reached by the
$b$-move to 12, which the backward $a$-chain does not count.
The aligned periodic background has value 2 at position 20;
also $BG(20)=\mex\{0,1,1\}=2$.
Thus the parity formula of \cite[Theorem~42]{pure} without a
phase correction does not extend to this pre-period.
\end{example}

\needspace{10\baselineskip}
\emph{A run crossing the boundary.}
For $S=\{7,13,24\}$, the recurrence through position 153 gives
equal length-24 windows starting at 93 and 130. The block of
length 37 is nonconstant and 37 is prime, so the least eventual
period is 37. Since $G(92)=3\ne1=G(129)$, we have $q=93$.
The values
\[
 (G(79),G(86),G(93))=(1,3,2)
\]
show that the run starts with 3 at 86. Thus $L_G(93)=1$,
and omitting the correction in \eqref{eq:headphase} would give
3 at 93, where the actual value is 2. From $q+a=100$ onward,
both $G(x-a)$ and $G(x)$ repeat every 37 steps. In $[100,137)$, high $a$-runs
begin only at 113, 116 and 133, each with 2. The condition
on run starts in \cite[Conjecture~1]{construction} therefore holds
here, yet the parity rule fails at $q$.

In Example~\ref{ex:boundaryfive}, every high run starts with 2,
yet distinct states have the same tail. There $G(7)=3$ and
$L_G(7)=1$, while the background has value 2 and depth 0 at 7.
Example~\ref{ex:infinite4923} shows how losing a lower-color input
can change a 3 to a 1.

\subsection{Infinite mixed orbits from natural sequences}\label{subsec:infinitenatural}
For both $\{2,5,11\}$ and $\{4,9,23\}$, repeated reverse updates
take $G$ to its periodic background. Both updates fix this word
on the circle. On the half-line, iterating $F$ from it gives
infinitely many states. After a transient, a finite set of
discrepancies from $G$ shifts thirteen places to the right every
two forward updates. The next lemma reduces the proof to one shift.

\begin{lemma}[Insertion of a tail period]\label{lem:periodinsertion}
Let $S$ be a nonempty finite set of positive moves, let $c=\max S$,
and let $G$ be its natural Grundy word. Suppose
$G(x+p)=G(x)$ for $x\ge q$, where $q\ge0$ and $p\ge1$ are
integers. Put $m=q+p+c$. For a labeling $V:\N\to\N$, define
\[
 (\mathcal I V)(x)=
 \begin{cases}
 V(x),&0\le x<q+p,\\
 V(x-p),&x\ge q+p.
 \end{cases}
\]
Write $\Delta_G(V)=\{x\in\N:V(x)\ne G(x)\}$.
The set of labelings
\[
 \{V:V(x)=G(x)\text{ for }0\le x<m\}
\]
is preserved by both $F$ and $\mathcal I$. On this set,
\begin{equation}\label{eq:insertioncommutes}
 F\mathcal I V=\mathcal I FV,\qquad
 \Delta_G(\mathcal I V)=\Delta_G(V)+p.
\end{equation}
Here $A+p=\{x+p:x\in A\}$. If such a $V$ satisfies
$F^dV=\mathcal I V$ for an integer $d\ge1$, then
\[
 F^{dj}V=\mathcal I^jV,\qquad
 \Delta_G(F^{dj}V)=\Delta_G(V)+jp\qquad(j\ge0).
\]
If $\Delta_G(V)$ is finite and nonempty, these states are all distinct.
\end{lemma}
\begin{proof}
Suppose $V=G$ on $[0,m)$. Every legal predecessor of $x<m$
also lies in $[0,m)$, so $FV(x)=FG(x)=G(x)$ there.
For $x<q+p$, insertion leaves this agreement unchanged.
For $q+p\le x<m$, we have $q\le x-p<m$, and hence
$\mathcal I V(x)=G(x-p)=G(x)$. This proves both invariance
assertions.

For $x<m$, both sides of the first identity in
\eqref{eq:insertioncommutes} therefore equal $G(x)$.
For $x\ge m$, every $x-s$ is at least $q+p$, while
$x-p\ge q+c\ge c$. All moves are thus legal at both $x$
and $x-p$, and
\[
 (F\mathcal I V)(x)
 =\mex\{V(x-p-s):s\in S\}
 =(FV)(x-p)=(\mathcal I FV)(x).
\]
This argument requires no assumption on the tail of $V$.

There are no discrepancies below $q+p$. At $x\ge q+p$,
periodicity of $G$ gives
\[
 \mathcal I V(x)\ne G(x)
 \quad\Longleftrightarrow\quad
 V(x-p)\ne G(x-p).
\]
All discrepancies of $V$ lie at positions at least $m$, so none
are lost when the index is shifted. This proves the second
identity in \eqref{eq:insertioncommutes}.
The invariant set permits repeated use of the commutation identity;
induction from $F^dV=\mathcal I V$ gives
$F^{dj}V=\mathcal I^jV$ and the stated discrepancy formula.
For finite nonempty $\Delta_G(V)$, its last position becomes
$\max\Delta_G(V)+jp$, which proves distinctness.
\end{proof}

\raggedbottom
\begin{theorem}[An infinite orbit from a natural word]\label{thm:infinitenatural}
For $S=\{2,5,11\}$, let $G$ be the natural Grundy word and put
$V_j=F^{10+2j}B^3G$. Then
\[
 \Delta_G(V_j)=\{38+13j+3k:0\le k\le7\}\qquad(j\ge0),
\]
and $V_j$ has value $1$ at every position in this set.
Its last discrepancy from $G$ is $59+13j$.
In particular, $\Orb(G)$ is infinite.
\end{theorem}
\begin{proof}
We will locate the eight discrepancies of $V_0$ and check that
$F^2 V_0=\mathcal I V_0$. Once we verify the required prefix
agreement, the insertion lemma gives the result for all $j$.

The natural word and its periodic background in absolute phase are
\begin{equation}\label{eq:infinite2511words}
 G=00110210011223(0210210011021)^\omega,
 \qquad U=(1021021001102)^\omega.
\end{equation}
To verify the natural recurrence, it suffices to check $0\le x<38$:
at $x\ge25=14+11$ all predecessors are in the tail, and
$25\le x<38$ covers its thirteen residues. The last 3 is at
position 13, and the nonconstant tail has prime length 13,
so $q=14$ and $p=13$. On the circle, the thirteen mex checks
give $F_{13}U=B_{13}U=U$.
These circular identities concern the tail; the ordinary $F$
still omits negative predecessors.

Reverse iteration reaches $U$ in three steps. The following table
specifies each infinite word by a prefix followed by $U(x)$ in
absolute phase; $r$ is the displayed prefix length.
\begin{center}
\begin{tabular}{@{}ccl@{}}
\toprule
$t$ & $r$ & Prefix of $B^tG$\\\midrule
0 & 14 & \texttt{00110210011223}\\
1 & 3  & \texttt{001}\\
2 & 1  & \texttt{3}\\
3 & 0  & empty\\
\bottomrule
\end{tabular}
\end{center}
For a row with prefix length $r$, its $B$-image needs checking
only at $0\le x<\max(0,r-2)$; every later input is in the
$B_{13}$-fixed tail. Thus the three transitions require only
twelve, one, and zero checks, respectively.

Set $W_t=F^tU$. We describe its finite discrepancies without
listing long prefixes. Since $FG=G$, any labeling $V$ satisfies
\begin{equation}\label{eq:forwarddefectcheck}
 \Delta_G(FV)\subseteq\Delta_G(V)+S
 =\{x+s:x\in\Delta_G(V),\ s\in S\}.
\end{equation}
Indeed, outside this set every legal input agrees with the
corresponding input of $G$. Hence each transition below is
verified by taking mex only at the finitely many sites in
$\Delta_G(W_t)+S$.

\begin{table}[htbp]
\centering
\small
\setlength{\tabcolsep}{5pt}
\begin{tabular}{@{}ccccc@{}}
\toprule
$t$ & Value 0 & Value 1 & Value 2 & Value 3\\\midrule
0 & $\{11\}$ & $\{0,13\}$ & $\{2\}$ & $\varnothing$\\
1 & $\{2,5,11\}$ & $\{13\}$ & $\varnothing$ & $\varnothing$\\
2 & $\varnothing$ & $\{4,7,13\}$ & $\varnothing$ & $\varnothing$\\
3 & $\{9,15,18\}$ & $\varnothing$ & $\{6\}$ & $\varnothing$\\
4 & $\varnothing$ & $\{11,17,20\}$ & $\varnothing$ & $\{14\}$\\
5 & $\{16,22,25,28,31\}$ & $\varnothing$ & $\{13,19\}$ & $\varnothing$\\
6 & $\varnothing$ & $\{18,24,27,30,33\}$ & $\varnothing$ & $\{15,21\}$\\
7 & $\{23,26,\ldots,44\}$ & $\varnothing$ & $\varnothing$ & $\varnothing$\\
8 & $\varnothing$ & $\{25,28,\ldots,46\}$ & $\varnothing$ & $\varnothing$\\
9 & $\{36,39,\ldots,57\}$ & $\varnothing$ & $\varnothing$ & $\varnothing$\\
10 & $\varnothing$ & $\{38,41,\ldots,59\}$ & $\varnothing$ & $\varnothing$\\
\bottomrule
\end{tabular}
\caption{Finite discrepancy certificate for $W_t=F^tU$ when
$S=\{2,5,11\}$. Each cell lists the positions where $W_t$ differs
from $G$ and has the column's value. At every unlisted position
$W_t=G$. Each ellipsis has step 3.}
\label{tab:infinite2511}
\end{table}

Table~\ref{tab:infinite2511} starts with the difference between the
two words in \eqref{eq:infinite2511words}. Every forward transition
in this table requires at most eleven candidate sites.
For example, the first candidate set is
$\{2,4,5,7,11,13,15,16,18,22,24\}$;
only $2,5,11,13$ retain discrepancies after the update, with
the values shown in the next row. The same rule verifies each
remaining row and proves that there are no omitted discrepancies.

\needspace{9\baselineskip}
The next two updates have a short local certificate.
For $W_{10}$, the candidate sites are exactly $x=40+3k$,
$0\le k\le10$, and all three predecessor values are 1.
The discrepancies of $W_{11}$ are consequently
$\{49,52,\ldots,70\}$, all with value 0.
For this word the candidate sites are exactly $x=51+3k$,
$0\le k\le10$, and all three predecessor values are 0.
The comparisons with $G$ are summarized below; input triples
are ordered by the moves $2,5,11$.
\begin{center}
\begin{tabular}{@{}ccccc@{}}
\toprule
Update & Candidate $x$ & Inputs & Output & $G(x)$\\\midrule
$W_{10}\mapsto W_{11}$ & $40+3k$ & $(1,1,1)$ & 0 &
$\begin{cases}0&0\le k\le2,\\1&3\le k\le7,\\2&8\le k\le10\end{cases}$\\[3pt]
$W_{11}\mapsto W_{12}$ & $51+3k$ & $(0,0,0)$ & 1 &
$\begin{cases}2&0\le k\le2,\\0&3\le k\le7,\\1&8\le k\le10\end{cases}$\\
\bottomrule
\end{tabular}
\end{center}
Thus $W_{12}$ differs from $G$ exactly at
$\{51,54,\ldots,72\}$, with value 1 at each position.
With $m=14+13+11=38$, the word $W_{10}$ agrees with $G$ on
$[0,m)$. Insertion shifts its eight discrepancies by 13 and
preserves their values, so the last table proves the infinite-word
identity $F^2W_{10}=W_{12}=\mathcal I W_{10}$.
Lemma~\ref{lem:periodinsertion}, together with $U=B^3G$, now
gives every asserted formula.
\end{proof}

\needspace{10\baselineskip}
\begin{example}[The same translation for $\{4,9,23\}$]\label{ex:infinite4923}
For $S=\{4,9,23\}$, the natural sequence is
\[
G=000011110222100001111022213(0002111002211)^\omega.
\]
Checking the recurrence for $0\le x<63$ verifies this formula:
for $x\ge50=27+23$, all predecessors lie in the tail, and the
thirteen checks at $50,\ldots,62$ cover every tail residue.
The nonconstant tail has prime length 13, so its least period is
$p=13$. The last 3 occurs at position 26, whereas the tail has
no 3, giving least pre-period $q=27$. At that last pre-period position,
\[
G(26)=3,\qquad
BG(26)=\mex\{G(30),G(35),G(49)\}
      =\mex\{2,0,2\}=1.
\]
Here a reverse update changes a 3 to a 1 in the pre-period.

The aligned background of $G$ is $U=(1000211100221)^\omega$. The thirteen
circular checks give $F_{13}U=B_{13}U=U$. Also $B^5G=U$: by
Proposition~\ref{prop:tail}, equality is automatic for
$x\ge27-5\cdot4=7$, and the seven remaining values are
\texttt{1000211}.

\needspace{10\baselineskip}
Put $W_t=F^tU$. The following three rows again list exactly the
discrepancy positions, grouped by their new value; all other
values agree with $G$.
\begin{center}
\begin{tabular}{@{}cccc@{}}
\toprule
$t$ & Value 0 & Value 1 & Value 2\\\midrule
11 & $\{69,88\}$ & $\varnothing$ & $\{64,83\}$\\
12 & $\varnothing$ & $\{73,92\}$ & $\varnothing$\\
13 & $\{82,101\}$ & $\varnothing$ & $\{77,96\}$\\
\bottomrule
\end{tabular}
\end{center}
For row $t=11$, the program \mbox{\nolinkurl{verify_infinite_orbits.py}} computes
$W_{11}=F^{11}U$ on the finite interval
$0\le x<253=11\cdot23$ and compares it with $G$ there.
Each update uses only smaller indices. For $x\ge253$, every
chain of eleven predecessor steps stays nonnegative, so the
circular identity gives $W_{11}(x)=U(x)=G(x)$.

For $t=12,13$, local checks suffice. By \eqref{eq:forwarddefectcheck}
we need only add each move to the preceding discrepancy positions.
This gives eight sites $\{68,73,78,87,92,97,106,111\}$ for $W_{12}$
and five sites $\{77,82,96,101,115\}$ for $W_{13}$.

Here $m=27+13+23=63$. The first row agrees with $G$ on
$[0,m)$, and the last row is its insertion by 13. Applying
Lemma~\ref{lem:periodinsertion} gives
\[
 \Delta_G\bigl(F^{11+2j}B^5G\bigr)
 =\{64+13j,69+13j,83+13j,88+13j\}\qquad(j\ge0).
\]
The first and third positions have value 2, and the second
and fourth have value 0. Their last discrepancy is $88+13j$,
so this natural word also has an infinite mixed orbit.
\end{example}

These two constructions give infinite families of reachable states.
The full mixed orbits are not classified here. In each family the
circular tail stays fixed, while the discrepancies move to the right.
Every fixed initial interval eventually agrees with $G$, as
Proposition~\ref{prop:forwardfront} predicts.

The ancillary files \nolinkurl{orbit_certificate.json} and
\nolinkurl{orbit_certificate.txt} give the local mex checks and
discrepancy tables for both games. For $\{4,9,23\}$ the program
recomputes the eleven updates on $[0,253)$, without storing
all intermediate arrays in the certificate.

\subsection{Seed outputs and ordinary half-line orbits}
A seed supplies the negative predecessors during generation only.
Subsequent updates use the ordinary half-line boundary.
Theorem~\ref{thm:onebit} determines the pre-period length from
the change indicator, but it does not determine the mixed orbit.

\emph{Invariance of seed outputs.}
For comparison, applying reverse mex across the seed boundary of a
generated word $X$ would use
\[
\mex\{X(i+s):s\in S,\ i+s\ge0\}\qquad(-c\le i<0).
\]
This operation uses only edges from nonnegative positions to the
negative seed positions. It differs from $B$ acting on the generated
half-line word.

For example, for $S=\{3,7,10\}$ the bi-infinite periodic word with period $0011303120212$ satisfies the forward recurrence, but its reverse-mex image has period word $0011202120212$. Both assertions follow by the thirteen residue checks. Thus even periodic seed solutions for an additive ruleset need not be $B$-fixed.

Let $c=\max S$ and suppose that $c-d\in S$ whenever $d\in S$ and $d<c$.
Let $X$ be a bi-infinite solution of the forward recurrence or
a seed output. For $x\ge0$, put
\[
 A_x=\{X(x+d):d\in S,\ d<c\},\qquad T_A(z)=\mex(A\cup\{z\}).
\]
Here $T_A^2$ denotes two applications of $T_A$.
The predecessors of $x+c$ are $x$ and the positions $x+d$
with $d\in S$, $d<c$. Consequently
\[
 X(x+c)=T_{A_x}(X(x)),\qquad BX(x)=T_{A_x}^2(X(x)).
\]
If $u<v$ are the first two colors missing from $A$, then
$T_A(u)=v$ and $T_A(z)=u$ for $z\ne u$. Thus $T_A^2$ fixes
exactly $u,v$. Proper coloring only excludes membership in $A_x$,
as the preceding example illustrates.

\begin{proposition}[A class fixed for every seed]\label{prop:everyseedexample}
For $S=\{a,2a,3a\}$, $a\ge1$, every seed of nonnegative
integers produces a purely periodic word $X$ with
period dividing $4a$ and $BX=X$.
\end{proposition}
\begin{proof}
Each residue class modulo $a$ updates by taking the mex of
its preceding three values. The first three outputs in each class are
pairwise distinct, since each excludes all earlier outputs
among its inputs. A mex of three inputs is at most 3 regardless
of the seed values. Thus the three outputs lie in $\{0,1,2,3\}$,
and the fourth output is the missing color. Thereafter these four
colors repeat from the first output. Thus $4a$ is a period
from the origin. At every position the three future inputs
are the other three colors, proving $BX=X$.
\end{proof}

\needspace{7\baselineskip}
\emph{Finiteness of seed orbits.}
Even when a seed output has a fixed circular tail, its ordinary
half-line orbit can be infinite. The forward convergence in
Proposition~\ref{prop:forwardfront} provides a way to prove this:
if every finite iterate still differs from the natural word, the
forward orbit cannot repeat.

\begin{example}[An infinite orbit from a periodic seed output]\label{ex:infiniteseed}
Take $S=\{1,3,4\}$ and
\[
 G=(0101232)^\omega,\qquad X=(1012320)^\omega.
\]
The seven circular checks give $F_7G=B_7G=G$,
and the legal boundary checks at $x=0,1,2,3$ give $0,1,0,1$.
Thus $G$ is the natural word. The word $X$ is a circular
translate, so its circular orbit also has one state.
Its bi-infinite periodic continuation has values $2320$ at $-4,-3,-2,-1$;
therefore $X$ is the output of that seed with all predecessors
retained during generation.

Proposition~\ref{prop:forwardfront} gives $F^tX(x)=G(x)$
for $x<t$. Since $X$ is circularly $F$-fixed and each
update reads at most four places to the left, induction gives
\[
 F^tX(x)=X(x)\qquad(x\ge4t).
\]
Thus no iterate equals $G$, as $X$ and $G$ differ on $7\N$.
Any repeated iterate would give a finite forward orbit, which
must reach $G$ by Proposition~\ref{prop:forwardfront}.
Hence all iterates are distinct and the mixed orbit is infinite,
although its circular projection is a singleton. This example starts
from the seed output $X$; Theorem~\ref{thm:infinitenatural} gives
infinite mixed orbits starting from natural sequences.
\end{example}

\needspace{12\baselineskip}
\section{Conclusions}\label{sec:conclusion}
On the half-line, reverse mex fixes the natural three-move
sequence exactly when the pre-period is empty and the high graph
of its period circle has no even path component.
Corollary~\ref{cor:completeinvariance} gives the arithmetic test
for primitive triples with $a\ge2$.
The even path lengths determine both actions on the circle.
At the origin, a single fixed circular state can support arbitrarily
large finite orbits or an infinite orbit. For natural and seeded
three-move sequences, one reverse update detects the exact
pre-period length through its change indicator.

\appendix

\section{A pre-periodic family with a complete mixed orbit}
\label{app:boundaryfamily}
The natural sequences in this appendix belong to the known
$b=2a$ classification of Zhang~\cite[Proposition~3.1]{zhang}.
We determine their complete half-line action graph. This gives
the same action graph for $S=\{a,2a,3aK+\rho\}$ at fixed $K\ge1$
throughout $0<\rho<a$.
We give the two backgrounds first and prove the two propositions
together. In both ranges all changes occur in the last
$\min(\rho,a-\rho)$ columns of the first $3K+1$ rows.

\needspace{14\baselineskip}
\begin{proposition}\label{prop:boundaryfamily}
Let $a,K,\rho$ be integers with
\[
 S=\{a,2a,3aK+\rho\},\qquad
 a\ge2,\quad K\ge1,\quad \lceil a/2\rceil\le\rho<a,
 \qquad Q=3K.
\]
Put $e_k=k\bmod3\in\{0,1,2\}$, also for negative $k$.
For $x\in\N$, write $x=ak+j$ with $k\in\N$ and $0\le j<a$, and define
\[
 U(ak+j)=
 \begin{cases}e_k,&j<\rho,\\e_{k-1},&j\ge\rho.\end{cases}
\]
Let $G$ and, for each integer $J$, $X_J$ agree with $U$ on the
residues $j<\rho$. On each residue $j\ge\rho$, set
\[
 G(ak+j)=
 \begin{cases}
 e_k,&k<Q,\\3,&k=Q,\\e_{k-1},&k>Q,
 \end{cases}
 \qquad
 X_J(ak+j)=
 \begin{cases}e_k,&0\le k\le J,\\e_{k-1},&k>J.
 \end{cases}
\]
For $J\ge0$, the index $J$ is the last row on which $X_J$ differs
from $U$; for $J<0$, set $X_J=U$. Then $G$ is the natural
Grundy word, its least pre-period is $(Q+1)a$, and
\[
 \Orb(G)=\{U\}\cup
 \{X_{3j},X_{3j+1}:0\le j<K\}\cup\{X_{Q-1},G\}.
\]
These $2K+3$ words are distinct. We number them in the order in
which $F$ visits them from $U$ by setting
\[
 Y_0=U,\quad Y_{2j+1}=X_{3j},\quad Y_{2j+2}=X_{3j+1}
 \quad(0\le j<K),\quad
 Y_{2K+1}=X_{Q-1},\quad Y_{2K+2}=G.
\]
The complete action is
\[
 FY_i=Y_{\min(i+1,2K+2)},\qquad
 BY_i=
 \begin{cases}
 Y_{\max(i-1,0)},&0\le i\le2K,\\
 Y_{2K-1},&i=2K+1,2K+2.
 \end{cases}
\]
In particular, $B^{2K}G=U$ and $F^{2K+2}U=G$, and
both exponents are minimal for the indicated iterations.
The word $U$ has period $3a$ and its circular orbit is a singleton.
\end{proposition}

\needspace{4\baselineskip}
This period need not be minimal. Example~\ref{ex:boundaryfive} has $3a=6$ and least period 3.
For $0<2\rho<a$ the formula for $U$ above would give the same color
to $ak+2\rho$ and $a(k-Q)+\rho$ for $k\ge Q$, although they differ
by $c$. We use a different background in this range.

\needspace{9\baselineskip}
\raggedbottom
\begin{proposition}\label{prop:smallrho}
Let $a,K,\rho$ be integers with $K\ge1$ and $0<2\rho<a$.
Set $c=3aK+\rho$ and $S=\{a,2a,c\}$.
Use $Q=3K$, $e_k=k\bmod3$, $x=ak+j$ and $0\le j<a$ as in
Proposition~\ref{prop:boundaryfamily}. Put
\[
 q=(Q+1)a,\qquad p=a+c=q+\rho,\qquad
 A=[0,\rho),\quad D=[\rho,a-\rho),\quad C=[a-\rho,a).
\]
Define $U$ by repeating the following first $p$ letters.
The last row contains only the columns in $A$.
\[
\begin{array}{c|ccc}
 &j\in A&j\in D&j\in C\\\hline
 0\le k<Q &e_k&e_k&e_{k-1}\\
 k=Q      &0&3&2\\
 k=Q+1    &1& &
\end{array}
\]
For every integer $J$, let $G$ and $X_J$ agree with $U$ outside
$E=\{ak+j:0\le k\le Q,\ j\in C\}$. On $E$ put
\[
 G(ak+j)=\begin{cases}e_k&k<Q,\\3&k=Q,\end{cases}
 \qquad X_J(ak+j)=\begin{cases}e_k&k\le J,\\e_{k-1}&k>J.\end{cases}
\]
Then $G$ is the natural word with least pre-period $q$ and least
eventual period $p$. Its circular tail is fixed by both operators.
With these words, the list of $2K+3$ states, the actions on the
$Y_i$ and both minimal iteration times in
Proposition~\ref{prop:boundaryfamily} hold unchanged.
\end{proposition}

\begin{proof}[Proof of Propositions~\ref{prop:boundaryfamily} and~\ref{prop:smallrho}]
We check the two backgrounds separately. In both cases the updates
reduce to the same calculation on rows once we locate the columns
that can change and check that no changes spread beyond them.

\emph{The two backgrounds.}
For $2\rho\ge a$ the formula for $U$ in
Proposition~\ref{prop:boundaryfamily} gives period $3a$.
On this circle the short inputs in either direction give the other
two colors in the cycle $012$. For $x=ak+j$, the value of $U(x+c)$
is $e_{k-1}$ if $j<a-\rho$ and $e_{k+1}$ otherwise. In the
first case $j<\rho$, so in both cases $U(x+c)\ne U(x)$.
Hence the long input in either direction duplicates a short one,
and both circular operators fix $U$.

For $0<2\rho<a$ use the circle of length $p=a+c$.
On the circle, follow the step $+a$. The last 1 of a column in
$A$ leads to the first 2 of a column in $C$. The last entries of
columns in $D,C$ are 3 and 2, respectively, and both lead to a
0 in column $j-\rho$ of $A\cup D$. Thus each cycle reads as
repetitions of $012$ with a 3 inserted at some of the gaps
between 2 and 0. Since $c\equiv-a\pmod p$, the circular inputs
for $F_p$ are at steps $-1,-2,1$ in this order of positions,
and those for $B_p$ are at $1,2,-1$. In either direction no
input repeats the current color. Each 1 sees 0, each 2 sees
0 and 1, and each 3 sees 0, 1 and 2. This proves circular
invariance. The 3's form a single nonempty proper interval in
ordinary residue order. Every period must fix its left endpoint,
so the least period is $p$.

\emph{Where the candidates can differ.}
In both cases put
\[
 C=[\max(\rho,a-\rho),a),\quad
 E=\{ak+j:0\le k\le Q,\ j\in C\},\quad q=(Q+1)a.
\]
Every listed candidate agrees with $U$ off $E$. In $C$ write
$z_k$ for its common value in row $k$ up to row $Q+2$.
In particular $(z_{Q+1},z_{Q+2})=(0,1)$, by the formula for $U$
in the first range and by subtracting $p$ in the second.

For $j\in C$ we have $0\le j-\rho<a-\rho\le\max(\rho,a-\rho)$.
Thus column $j-\rho$ lies outside $C$. Its first three entries
are $0,1,2$ in both backgrounds, since $Q\ge3$.
At $x=ak+j\in E$ the long predecessor is legal only for $k=Q$,
when $U(j-\rho)=0=e_Q$. The long successor lies outside $E$ in
column $j+\rho-a\in[0,\rho)$. Its value is $e_{k+1}$.
Indeed, for $2\rho\ge a$ its row is $k+Q+1$. For $2\rho<a$,
$U(x+c)=U(x-a)=e_{k-2}$, where for $k=0$ the residue of $x-a$
lies in row $Q+1$ of $A$. Thus for $0\le k\le Q$ we have
\begin{equation}\label{eq:boundaryscalar}
\begin{aligned}
 (Fz)_k&=\mex\bigl(
 \{z_{k-1}:k\ge1\}\cup\{z_{k-2}:k\ge2\}
 \cup\{e_k:k\ge Q\}\bigr),\\
 (Bz)_k&=\mex\{z_{k+1},z_{k+2},e_{k+1}\}.
\end{aligned}
\end{equation}
For $2\rho\ge a$ we may extend $z_k$ and these formulas to all rows of $C$,
since both long steps, when legal, reach columns below $\rho$.

\emph{No changes outside $E$.}
For $F$ at $x<c$ outside $E$, the legal short inputs give $e_k$,
starting with 0 and 1 in the first two rows. For $x\ge c$ all
inputs are legal, so we need only check those $x$ with a predecessor
in $E$. A short predecessor in $E$ is possible only in rows
$Q+1,Q+2$ of $C$. The inputs there are
\[
 (z_Q,z_{Q-1},1),\qquad (0,z_Q,2).
\]
Their mex values are 0 and 1 since $z_Q\in\{2,3\}$ and
$z_{Q-1}\in\{1,2\}$. If the long predecessor is $y=ak+j\in E$,
then $U(y+c)=e_{k-2}$ as above. Both short predecessors lie outside $E$ and already
supply every smaller color, since a 1 follows a 0 and a 2 follows
$01$ in $a$-order. The input $z_k\in\{e_k,e_{k-1},3\}$ differs
from $e_{k-2}$.

For $B$ no short successor of a position outside $E$ lies in $E$.
A long successor lies in $E$ only at $x=j-\rho$ with $j\in C$.
The inputs $(1,2,z_Q)$ give the required 0.

\emph{The common action graph.}
In both ranges we use \eqref{eq:boundaryscalar} on $E$ only
for $0\le k\le Q$. For the forward outputs in rows $Q+1,Q+2$
of $C$ we use the values 0 and 1 just proved outside $E$.
Together these calculations give
\[
\begin{array}{c|c|c|l}
 Z&FZ&BZ&\text{range}\\\hline
 U&X_0&U&\\
 X_{3j}&X_{3j+1}&X_{3j-2}&0\le j<K\\
 X_{3j+1}&X_{3j+3}&X_{3j}&0\le j<K-1\\
 X_{Q-2}&X_{Q-1}&X_{Q-3}&\\
 X_{Q-1}&G&X_{Q-3}&\\
 G&G&X_{Q-3}&
\end{array}
\]
\needspace{9\baselineskip}
For a listed $X_J$ with $J\ge0$, only rows $J+1,J+2$
can change under $F$. Before the long move is legal, their
outputs are $(1,1)$ for $J\equiv0$ and $(2,0)$ for
$J\equiv1\pmod3$; the top cases $J=Q-2,Q-1$ give
$(2,2),(3,0)$, respectively. Under $B$, the frontier rows
$J-1,J$ give $(1,2),(0,0),(0,1)$ for $J\equiv0,1,2$
modulo 3, respectively, with negative rows omitted.
For $G$, the $F$-outputs at $Q,Q+1,Q+2$ are $(3,0,1)$,
and the $B$-outputs at $Q-2,Q-1,Q$ are $(0,1,2)$.
Row 0 gives $FU=X_0$ and $BX_0=U$. On the remaining rows of $E$, the three-color cycles are unchanged. This proves the table,
including $K=1$, when its third row has an empty range.

Since $FG=G$, uniqueness of the recurrence with legal predecessors
identifies $G$ as the natural word. It agrees with $U$ from $q$
onwards, and $G(q-1)=3\ne2=U(q-1)$. Thus \eqref{eq:lastbackgrounddifference}
gives the least pre-period $q$ in both ranges.

\needspace{7\baselineskip}
The last row of disagreement in $C$ distinguishes each listed
$X_J$ with $J\ge0$ from $U$ and from the others. Only $G$ has a 3
in row $Q$ of $C$. The table shows that these $2K+3$ states are closed under both operations. From $G$, the first $B$-step reaches $Y_{2K-1}$ and
the remaining $2K-1$ steps descend to $U$. From $U$, successive
$F$-steps visit every state in order, reaching $G$ after $2K+2$
steps. This proves reachability and both minimal times.
\end{proof}

The choice $a=2$, $\rho=K=1$ gives Example~\ref{ex:boundaryfive}.
For $2\rho\ge a$ and fixed $a,\rho$, the background $U$ is independent
of $K$. Thus no bound on the size of a natural half-line orbit can
depend only on its periodic background.

The two games in Example~\ref{ex:bitnatural} illustrate the change
at $2\rho=a$. For $\{3,6,10\}$ and $\{3,6,11\}$ the least periods
are 13 and 9, but the two action graphs are identical, each with
five states. Only in the range $2\rho\ge a$ does the background
stay fixed as $K$ varies.

In either range, a bijection of $\Orb(G)$ exchanging $F$ and $B$
would exchange their
unique fixed states $G,U$ and equate the opposite first hitting
times $2K+2$ and $2K$. Hence no such bijection exists. The
boundary can therefore destroy the
operator-exchanging symmetry of the periodic path model.

The ancillary program \nolinkurl{verify_extensions.py} checks both
ranges for $2\le a\le20$ and $1\le K\le6$, and checks
Theorem~\ref{thm:losingreflection} on primitive triples with $c\le60$.
These finite checks are independent of the proofs.

\section*{Generative AI disclosure}
The principal mathematical ideas and research direction are the author's.
Anthropic's Claude and OpenAI's ChatGPT and Codex assisted with
numerical exploration, the development and verification of proofs,
and drafting and revising the manuscript.
The author takes full responsibility for the mathematical statements
and the manuscript.

\end{document}